\documentclass[11pt]{amsart}

\usepackage[hmargin=1.12in,vmargin=1.10in]{geometry}
\usepackage{amsmath,amssymb,amsthm}
\usepackage{mathtools}
\usepackage[utf8]{inputenc}
\usepackage[T1]{fontenc}
\usepackage{lmodern}
\usepackage{microtype}
\usepackage{enumitem,needspace}
\usepackage{xcolor}
\usepackage{tikz}
\usetikzlibrary{shapes.geometric}
\usepackage[colorlinks=true,linkcolor=blue!50!black,citecolor=blue!50!black,urlcolor=blue!50!black]{hyperref}

\hypersetup{pdftitle={Every graph with no K7-minus minor is 6-colorable},
  pdfauthor={Ken-ichi Kawarabayashi and Alexandre Simon}}
\newtheorem{theorem}{Theorem}
\newtheorem{lemma}[theorem]{Lemma}
\newtheorem{corollary}[theorem]{Corollary}
\newtheorem{observation}[theorem]{Observation}
\newtheorem{claim}{Claim}[section]
\theoremstyle{remark}

\newcommand{\Km}{K_7^-}
\newcommand{\Koct}{K_{2,2,2,2}}
\newcommand{\eps}{\varepsilon}
\DeclareMathOperator{\bd}{\partial}

\title[Graphs with no $K_7^-$ minor]{Every graph with no $K_7^-$ minor is $6$-colorable}

\author{Ken-ichi Kawarabayashi}
\address{National Institute of Informatics and The University of Tokyo, Tokyo, Japan}
\email{k\_keniti@nii.ac.jp}
\thanks{K.~Kawarabayashi acknowledges support from the Alexander von Humboldt Foundation (Humboldt Research Award), JSPS KAKENHI Grant Numbers JP26K21777 and JP25K24465, and JST ASPIRE (JPMJAP2302).}

\author{Alexandre Simon}
\address{National Institute of Informatics, Tokyo, Japan, and The Graduate University for Advanced Studies (SOKENDAI), Hayama, Japan}
\email{alexandresimon@nii.ac.jp}
\thanks{This work was supported by JST, the establishment of university fellowships towards the creation of science technology innovation, Grant Number JPMJFS2136.}


\begin{document}

\begin{abstract}
Let $K_7^-$ denote the graph obtained from the complete graph on seven vertices by deleting one edge. We prove that every graph with no $K_7^-$ minor is $6$-colorable, confirming a conjecture of Norin and Totschnig. Our main ingredient is a sharp density theorem: every $5$-connected graph on $n$ vertices with at least $4n-8$ edges contains a $K_7^-$ minor, with $K_{2,2,2,2}$ as the unique exception. This improves the $4n-2$ threshold conjectured by Dvořák, Norin and Rahman. We also extend the density theorem to $4$-bilight graphs on at least three vertices: the exceptional graphs have exactly $4n-8$ edges and contain an induced copy of $K_{2,2,2,2}$.
\end{abstract}

\maketitle

\section{Introduction}

Hadwiger~\cite{Hadwiger} conjectured that every graph with no $K_t$ minor is $(t-1)$-colorable. Robertson, Seymour and Thomas~\cite{RST} settled the case $t=6$. A recent preprint~\cite{HadCounterexample} reports counterexamples to the general conjecture. The case $t=7$ remains open. Kawarabayashi and Toft~\cite{KT} proved that every $7$-chromatic graph contains a $K_7$ minor or a $K_{4,4}$ minor.

A natural approach to the case $t=7$ is to replace $K_7$ by a graph $H$ obtained from $K_7$ by deleting edges. A graph with no $H$ minor has no $K_7$ minor, so an affirmative answer to Hadwiger's conjecture for $t=7$ would imply that every graph with no $H$ minor is $6$-colorable. Let $\Km$, $K_7^{\vee}$ and $K_7^{=}$ denote the graphs obtained from $K_7$ by deleting one edge, two adjacent edges and two independent edges, respectively. Jakobsen~\cite{Jak71} proved that every graph with no $\Km$ minor is $7$-colorable (see also Albar~\cite[Theorem~1]{Albar}). Norin and Totschnig~\cite{NT} proved that every graph with no $K_7^{\vee}$ minor is $6$-colorable, and Dvořák, Norin and Rahman~\cite{DNR} proved the same for $K_7^{=}$. Every graph obtained from $K_7$ by deleting at least one edge is a subgraph of $\Km$, so the case $H=\Km$ is the strongest statement of this kind short of Hadwiger's conjecture for $t=7$ itself. Our main result settles this case, as conjectured by Norin and Totschnig~\cite[Conjecture~21]{NT}.\footnote{Erginsoy's draft~\cite{Erginsoy} also states this coloring result.}

\begin{theorem}\label{thm:color}
Every graph with no $\Km$ minor is $6$-colorable.
\end{theorem}

We derive the coloring result from a density bound for $5$-connected graphs, following the approach of~\cite{NT,DNR}. Norin and Totschnig established a sharp density bound for $4$-connected graphs with no $K_7^{\vee}$ minor, and Dvořák, Norin and Rahman proved a density theorem for $5$-connected graphs with no $K_7^{=}$ minor, subsequently sharpened by Chang, Deng, Tang and Yang~\cite{CDTY}.

For $\Km$, Jakobsen~\cite[Theorem~4]{Jak2} proved that every graph on $n\ge7$ vertices with at least $(9n-24)/2$ edges contains a $\Km$ minor, unless it can be built from copies of $K_6$ and $\Koct$ by repeatedly identifying a four-vertex clique in one graph with a four-vertex clique in another disjoint graph, vertex for vertex. Apart from $\Koct$ itself, these exceptional graphs have separations of order four. Dvořák, Norin and Rahman~\cite[Conjecture~1.5]{DNR} therefore conjectured that every $5$-connected graph on $n$ vertices with at least $4n-2$ edges contains a $\Km$ minor. We prove the following sharp strengthening.

\begin{theorem}\label{thm:main}
Let $G$ be a simple $5$-connected graph on $n$ vertices with at least $4n-8$ edges. Then $G$ contains a $\Km$ minor, or $G$ is isomorphic to $\Koct$.
\end{theorem}

\begin{proof}[Proof of Theorem~\ref{thm:color}]
Suppose otherwise, and let $G$ be a counterexample minimizing $|V(G)|+|E(G)|$. Then every proper minor of $G$ is $6$-colorable, so $G$ is $7$-connected and has at least $4|V(G)|-2$ edges by~\cite[Theorem~1.6]{DNR}. By Theorem~\ref{thm:main}, $G$ is isomorphic to $\Koct$, which has only $4|V(G)|-8$ edges. This is a contradiction.
\end{proof}

The graph $\Koct$ is $6$-connected and has $24=4\cdot8-8$ edges. Deleting a vertex from it leaves a graph on seven vertices with three missing edges, and contracting an edge leaves one with two missing edges. Hence every minor of $\Koct$ on seven vertices has at most nineteen edges, and $\Koct$ has no $\Km$ minor.

The bound $4n-8$ cannot be lowered either. For $n\ge 7$, the join $K_3\vee C_{n-3}$, obtained from a disjoint triangle and an $(n-3)$-vertex cycle by adding all edges between them, has $4n-9$ edges. It is $5$-connected because after deleting at most four vertices, either at least one of the three universal vertices lies outside the deleted set or at most one vertex of the cycle has been deleted and the remaining part of the cycle is connected. Suppose that it contains a $\Km$ minor. At most three branch sets of a $\Km$ model contain a universal vertex, so at least four lie in the cycle. Choose four of these branch sets and contract them in the cycle. The resulting four vertices span at least five edges, since any four vertices of $\Km$ do. This contradicts the fact that every minor of a cycle has maximum degree at most two. Together with Theorem~\ref{thm:main}, this shows that the maximum number of edges in a $5$-connected $n$-vertex graph with no $\Km$ minor is $4n-9$ for $n\ge 7$, $n\ne8$, and $24$ for $n=8$.

The density theorem also extends beyond $5$-connected graphs. Write $e(G)=|E(G)|$, and for $X\subseteq V(G)$, let $G-X$ denote the graph obtained by deleting $X$ from $G$. Following Dvořák, Norin and Rahman~\cite{DNR}, define the \emph{weight} of $X$ by
\[
\rho_G(X)=e(G)-e(G-X)-4|X|.
\]
A graph $G$ is \emph{$4$-bilight} if it has no two disjoint, anticomplete nonempty vertex sets of positive weight, each with at most four neighbors outside itself. Every $5$-connected graph is $4$-bilight. Chang, Deng, Tang and Yang~\cite[Theorem~1.3]{CDTY} showed that the bound $4n-8$ forces a $K_7^{=}$ minor in every $4$-bilight graph on $n\ge3$ vertices. We obtain the stronger minor $\Km$ in the same class, with an exception at equality.

\begin{theorem}\label{thm:bilight}
Let $G$ be a simple $4$-bilight graph on $n\ge3$ vertices with at least $4n-8$ edges. Then $G$ contains a $\Km$ minor, or $e(G)=4n-8$ and $G$ contains an induced copy of $\Koct$.
\end{theorem}

In particular, the bound $4n-7$ forces a $\Km$ minor in every $4$-bilight graph on $n\ge3$ vertices and is sharp for every $n\ge8$. Indeed, let $J$ be obtained from $\Koct$ by adding $n-8$ independent vertices, each with neighborhood a fixed four-vertex clique of $\Koct$. Then $e(J)=4n-8$. Suppose that $J$ contains a $\Km$ minor, and fix a model. Since the added vertices are independent, a branch set disjoint from the original copy of $\Koct$ consists of a single vertex of degree four in $J$, impossible because $\Km$ has minimum degree five. Thus every branch set meets the original copy of $\Koct$. Deleting the added vertices from each branch set preserves connectivity, since their common neighborhood is a clique. Moreover, any added vertex belonging to a branch set has a neighbor in that branch set in the fixed four-vertex clique. If it has a neighbor in another branch set, these two neighbors are adjacent. Deleting the added vertices therefore yields a $\Km$ model in $\Koct$, a contradiction. Every set consisting only of added vertices has weight zero. Two disjoint, anticomplete sets of positive weight would therefore both meet $\Koct$, necessarily in the two vertices of one independent pair, one in each set. Each would have at least six boundary vertices in $\Koct$. Hence $J$ is $4$-bilight.

\subsection*{Outline of the proof}

We use the terminology introduced in Section~\ref{sec:prelim}. In Section~\ref{sec:orientation}, we show that for every proper separation $(X,S,Y)$ of order five in a $5$-connected graph $G$ on $n$ vertices with at least $4n-8$ edges and no $\Km$ minor, exactly one of $G[X\cup S]$ and $G[Y\cup S]$ contains a $K_5$ minor rooted at $S$. If $G[X\cup S]$ contains such a minor, then $\rho_G(Y)\le1$: otherwise, a rooted minor theorem of Chang, Deng, Tang and Yang would provide the two additional branch sets needed for a $\Km$ model. In Section~\ref{sec:moving}, we fix a minimum-order counterexample to Theorem~\ref{thm:main}. By moving the separator to enlarge the light component while preserving a rooted model, we rule out a $K_5$ with at most two independent edges deleted as a rooted minor of the corresponding closed side. If $G[S]$ contained a $4$-cycle, contracting the light component into the fifth root would give such a model.

In Section~\ref{sec:octahedron}, we exclude vertices of degree six whose neighborhoods induce $K_{2,2,2}$, using three representations supplied by the two-paths theorem. Consequently, contracting a connected set of at least two vertices cannot yield a $5$-connected graph satisfying the density bound. The weight bound established in Section~\ref{sec:connected-set-bound} then forces every $5$-separator to isolate a vertex of degree five. In Section~\ref{sec:completion}, a further contraction argument yields $6$-connectivity, and a minimum-degree argument reduces the proof to neighborhoods of order six or seven, handled by the octahedral-neighborhood lemma and the degree-seven neighborhood lemma, respectively. The proofs of the local rooted-minor lemma and the degree-seven neighborhood lemma are given in Appendices~\ref{app:local} and~\ref{app:deg7}, respectively.

In Section~\ref{sec:bilight}, we prove Theorem~\ref{thm:bilight} by induction on the number of vertices. Let $G$ satisfy its hypotheses and contain no $\Km$ minor. If $G$ has a reducible set, as defined in Section~\ref{sec:prelim}, we apply induction to its reduction. Otherwise, we prove that $G-v$ is $4$-bilight for every vertex $v$. We then apply induction if $G$ has a vertex of degree at most four. In the remaining case, we prove that $G$ is $5$-connected and apply Theorem~\ref{thm:main}.

\section{Preliminaries}\label{sec:prelim}

All graphs are finite and simple, and contractions suppress loops and parallel edges. For $U\subseteq V(G)$, write $G[U]$ for the subgraph induced by $U$. For $v\in V(G)$, write $G-v=G-\{v\}$. We often identify $U$ with $G[U]$; in particular, $U$ is connected if $G[U]$ is. We also identify a component with its vertex set when convenient. For a nonempty connected set $U$, write $G/U$ for the graph obtained by contracting $U$ to one vertex. For an edge $uv$, write $G/uv=G/\{u,v\}$.

For a vertex $v$, let $N_G(v)$ be its neighborhood, $N_G[v]=N_G(v)\cup\{v\}$, and $d_G(v)=|N_G(v)|$. Write $d_U(v)=|N_G(v)\cap U|$ when the ambient graph is clear. For $U\subseteq V(G)$, its \emph{boundary} $\bd_G U$ is the set of vertices outside $U$ with a neighbor in $U$. Write $N_G[U]=U\cup\bd_G U$. For disjoint sets $U,V$, let $e_G(U,V)$ count the edges with one end in each set. The sets are \emph{adjacent} if $e_G(U,V)>0$, \emph{anticomplete} if $e_G(U,V)=0$, and \emph{complete to each other} if $e_G(U,V)=|U||V|$. For all $U,W\subseteq V(G)$,
\begin{equation}\label{eq:boundary-submodularity}
|\bd_G(U\cup W)|+|\bd_G(U\cap W)|\le|\bd_G U|+|\bd_G W|,
\end{equation}
since $N_G[U\cup W]=N_G[U]\cup N_G[W]$, $N_G[U\cap W]\subseteq N_G[U]\cap N_G[W]$ and $|\bd_G U|=|N_G[U]|-|U|$.

We write $G_1+G_2$ for the disjoint union of two graphs. For distinct vertices $x,y$ of a graph $G$, write $G+xy$ and $G-xy$ for the graphs obtained by adding and deleting the edge $xy$, respectively. For a positive integer $m$, write $mG$ for the disjoint union of $m$ copies of $G$. We write $P_k$ and $C_k$ for the path and cycle on $k$ vertices, and $\delta(G)$, $\Delta(G)$, and $\alpha(G)$ for the minimum degree, maximum degree, and independence number. We write $K_{a_1,\ldots,a_k}$ for the graph with $k$ independent parts of sizes $a_1,\ldots,a_k$ and all edges between distinct parts, and $\overline H$ for the complement of $H$. The weight defined in the introduction can also be written as
\[
\rho_G(U)=e(G[U])+e_G(U,\bd_G U)-4|U|.
\]
We define the \emph{surplus} of $G$ by
\[
\eps(G)=e(G)-4|V(G)|+8.
\]
We omit subscripts when the graph is clear, and we set $\rho(\emptyset)=0$. Counting degrees gives
\begin{equation}\label{eq:degsum}
\sum_{u\in U} d_G(u)=8|U|+2\rho_G(U)-e_G(U,\bd_G U).
\end{equation}

A \emph{separation} of $G$ is a partition $(X,S,Y)$ of $V(G)$, allowing empty parts, such that there is no edge between $X$ and $Y$; it is \emph{proper} if $X$ and $Y$ are nonempty, and its \emph{order} is $|S|$. A separation of order $k$ is a \emph{$k$-separation}. We call $X$ and $Y$ its \emph{strict sides} and $G[X\cup S]$ and $G[Y\cup S]$ its \emph{closed sides}. If $(X,S,Y)$ is a proper separation of order five, then
\begin{equation}\label{eq:sepweight}
\rho(X)+\rho(Y)=12-e(G[S])+\eps(G).
\end{equation}
A graph is \emph{$k$-connected} if it has at least $k+1$ vertices and deleting any set of fewer than $k$ vertices leaves it connected. Equivalently, a graph on at least $k+1$ vertices is $k$-connected if it has no proper separation of order less than $k$.

A \emph{separating set} of $G$ is a set $S\subseteq V(G)$ such that $G-S$ has at least two components. A \emph{$5$-separator} is a separating set of size five. If $S$ is a $5$-separator of a $5$-connected graph $G$, every component of $G-S$ has boundary $S$. A strict side of a separation of order five is \emph{light} if its weight is at most one and \emph{heavy} otherwise. An edge of a $5$-connected graph is \emph{$5$-contractible} if contracting it yields a $5$-connected graph.

\begin{observation}\label{obs:contractible}
Let $K$ be a $5$-connected graph on at least seven vertices. An edge $uv$ of $K$ is $5$-contractible if and only if no $5$-separator of $K$ contains both $u$ and $v$.
\end{observation}

\begin{proof}
A separating set of at most four vertices in $K/uv$ must contain the contracted vertex. Replacing it by $u$ and $v$ gives a separating set of $K$ of size at most five, hence exactly five. Conversely, a $5$-separator containing both ends of $uv$ gives a separating set of size four in $K/uv$.
\end{proof}

\subsection*{Rooted minors}
A model of a graph $F$ as a minor of $H$ is a family $(B_t:t\in V(F))$ of pairwise disjoint nonempty connected vertex sets of $H$, called \emph{branch sets}, such that $e_H(B_t,B_u)>0$ for every edge $tu\in E(F)$. Extra adjacencies are allowed. Thus $F$ is a minor of $H$ if and only if it has a model in $H$. Equivalently, $F$ is isomorphic to a graph obtained by contracting edges of a subgraph of $H$.

A \emph{rooted graph} is a graph $H$ together with a set $S\subseteq V(H)$ of \emph{roots}. The other vertices are \emph{nonroots}, and an edge with both ends in $S$ is a \emph{root edge}. If distinct vertices of $F$ are labeled by the elements of $S$, a model of $F$ in $H$ is rooted at $S$ if $B_s\cap S=\{s\}$ for each $s\in S$. The remaining branch sets contain no root and are called \emph{free}. In this case, we say that $F$ is a minor of $H$ rooted at $S$. When $S$ has five vertices and $f$ is a pair of vertices of $S$, we write $K_5-f$ for the graph obtained from the complete graph on $S$ by deleting $f$. The \emph{rooted weight} of $(H,S)$ is
\[
r(H,S)=\rho_H(V(H)\setminus S)=e(H)-e(H[S])-4|V(H)\setminus S|.
\]
For a separation $(X,S,Y)$ of $G$, we have $r(G[X\cup S],S)=\rho_G(X)$ and similarly for $Y$.
We say that $(H,S)$ is \emph{internally $k$-connected} if every nonempty set of nonroots has at least $k$ vertices in its boundary. A rooted graph with $k$ roots is \emph{$4$-light} if every nonempty set $U$ of nonroots with $|\bd_H U|\le k-1$ satisfies $\rho_H(U)\le0$. In particular, an internally $k$-connected graph with $k$ roots is $4$-light. Neither property depends on the edges between the roots.

An $S$--$T$ path has an initial vertex in $S$ and a terminal vertex in $T$, and meets each of these sets only at the corresponding end. A single vertex of $S\cap T$ is a trivial $S$--$T$ path of length zero.

\begin{observation}\label{obs:linkage}
Let $(H,S)$ be an internally $k$-connected graph with $|S|=k$, and let $T\subseteq V(H)$ have at least $k$ vertices. Then $H$ contains $k$ vertex-disjoint $S$--$T$ paths.
\end{observation}

\begin{proof}
Otherwise, by Menger's theorem, some set $Z$ of fewer than $k$ vertices meets every $S$--$T$ path. Since $|T|\ge k>|Z|$, some component of $H-Z$ meets $T\setminus Z$. It contains no root and has boundary contained in $Z$. This contradicts internal $k$-connectivity.
\end{proof}

\Needspace{9\baselineskip}
We use the following rooted extremal theorem of Dvořák (see also~\cite[Theorem~2.6]{DNR}).

\begin{theorem}[Dvořák~{\cite[Theorem~4]{Dvorak}}]\label{thm:dvorak}
Let $(H,S)$ be a $4$-light graph with five roots and rooted weight $r\ge 1$, and let $t(r)$ be given by the table below. Then every graph $F$ with vertex set $S$ and at most $t(r)$ edges is a minor of $H$ rooted at $S$, except possibly when $r=3$ and $F\cong K_2+K_3$.
\[
\begin{array}{c|ccccccc}
r & 1 & 2 & 3 & 4 & 5 & 6 & \ge 7\\\hline
t(r) & 1 & 3 & 4 & 6 & 8 & 9 & 10
\end{array}
\]
\end{theorem}

A \emph{$W^+$-model} rooted at a set $S$ of five vertices consists of seven pairwise disjoint nonempty connected vertex sets: five branch sets $(B_s:s\in S)$ with $B_s\cap S=\{s\}$, and two free branch sets $B_a,B_b$, where $a,b$ are distinct labels outside $S$. For at least ten of the eleven pairs in
\[
\{ab\}\cup\{as,bs:s\in S\},
\]
the corresponding branch sets are adjacent. A $W^+$-model is a rooted minor model of a member of the class $\mathcal W^+$ in~\cite[Sections~2 and~3.2]{CDTY}.

\begin{theorem}[Chang, Deng, Tang and Yang~{\cite[Theorem~3.3]{CDTY}}]\label{thm:cdty}
Let $(H,S)$ be a $4$-light graph with five roots and rooted weight at least two. Then $H$ contains a $W^+$-model rooted at $S$.
\end{theorem}

The following observation will be used repeatedly.

\begin{observation}\label{obs:glue}
Let $(X,S,Y)$ be a separation of order five of a graph $G$. If $G[X\cup S]$ contains a $K_5$ minor rooted at $S$ and $G[Y\cup S]$ contains a $W^+$-model rooted at $S$, then $G$ contains a $\Km$ minor.
\end{observation}

\begin{proof}
For $s\in S$, let $B_s^X$ and $B_s^Y$ be the branch sets at $s$ in the two models, and put $B_s=B_s^X\cup B_s^Y$. Let $B_a,B_b$ be the free branch sets of the $W^+$-model. The seven sets $B_s$ ($s\in S$), $B_a$ and $B_b$ are connected and pairwise disjoint, since the closed sides meet only in $S$ and the two branch sets at each root meet at that root. The rooted $K_5$ supplies all ten adjacencies among the sets $B_s$, and the $W^+$-model supplies at least ten adjacencies involving $B_a$ or $B_b$. Thus the seven sets form a $\Km$ model.
\end{proof}

\begin{lemma}\label{lem:noK5}
Let $G$ be a $5$-connected graph with $\eps(G)\ge 0$ and no $\Km$ minor. Then $G$ contains no $K_5$ subgraph.
\end{lemma}

\begin{proof}
Suppose that $S$ induces a $K_5$, and consider $G$ rooted at $S$. By $5$-connectivity this rooted graph is $4$-light, and its rooted weight is $\eps(G)+2\ge 2$. Theorem~\ref{thm:cdty} gives a $W^+$-model rooted at $S$. The edges of $G[S]$ supply all ten adjacencies among its rooted branch sets, so the seven sets form a $\Km$ model.
\end{proof}

We also need the reduction lemma of Dvořák, Norin and Rahman. A \emph{dart} is a graph with four roots and one further vertex adjacent to all of them, in which the roots induce $P_3+K_1$. Let $(H,S)$ be a rooted graph. A nonempty set $U$ of nonroots is \emph{reducible} if $|\bd U|\le 4$, $\rho(U)\le 0$, and $H[U\cup\bd U]$, rooted at $\bd U$, contains as a rooted minor either a clique on $\bd U$ or, when $|\bd U|=4$ and $|U|\ge 2$, a dart. To reduce $U$, take such a clique or dart $D$, with its roots labeled by $\bd U$ and, in the dart case, a new label for its nonroot. The \emph{reduction} of $U$ is $(H-U)\cup D$, with equally labeled boundary vertices identified. We call this a \emph{clique reduction} or a \emph{dart reduction}, according to the choice of $D$. This is the reducent of~\cite{DNR}. It is a rooted minor of $H$ with fewer vertices than $H$, since $U$ is nonempty and a new vertex is added only in the dart case, where $|U|\ge 2$. When $\bd U=\varnothing$, the clique on $\bd U$ is the empty graph and the reduction is $H-U$. For an unrooted graph $G$, we use the same definition with no roots, requiring in addition that $|V(G)\setminus U|\ge3$.

\begin{theorem}[Dvořák, Norin and Rahman~{\cite[Lemma~3.3]{DNR}}]\label{thm:reduction}
Let $(H,S)$ be a $4$-light graph with five roots, and let $U$ be an inclusion-maximal reducible set. Then the graph obtained by reducing $U$ is $4$-light and has rooted weight at least $r(H,S)$.
\end{theorem}

Theorem~\ref{thm:reduction} is the five-rooted case of~\cite[Lemma~3.3]{DNR}. For five roots, the rooted $4$-bilight condition of~\cite{DNR} says that every nonempty set $U\subseteq V(H)\setminus S$ with $|\bd_H U|\le4$ satisfies $\rho_H(U)\le0$. This is precisely our $4$-lightness condition. The rooted $4$-density of~\cite{DNR} is $r(H,S)$.

For four roots we use the following consequence of Dvořák's rooted density theorem, stated as~\cite[Theorem~2.7]{DNR} (see also~\cite[Corollary~13]{Dvorak}). For four roots, the boundary threshold in the definition of $4$-lightness is three.

\begin{theorem}[Dvořák~\cite{Dvorak}]\label{thm:rootedK4}
Let $(H,S)$ be a $4$-light graph with four roots and rooted weight at least two. Then $H$ contains a $K_4$ minor rooted at $S$.
\end{theorem}

In~\cite[Theorem~2.7]{DNR} the hypothesis is only that the rooted weight is positive, and there is one further outcome; that outcome requires the roots to be independent and the rooted weight to be exactly one, so it does not arise here.

Finally, we use the two-paths theorem of Seymour~\cite{Seymour} and Thomassen~\cite{Thomassen}, in the form given by Fabila-Monroy and Wood.

\begin{theorem}[{\cite[Lemma~2]{FW}}]\label{thm:twopaths}
Let $a_1,b_1,a_2,b_2$ be distinct vertices of a graph $H$. If $H$ contains no two vertex-disjoint paths joining $a_1$ to $b_1$ and $a_2$ to $b_2$, then $H$ is a spanning subgraph of a graph obtained from a plane graph with outer boundary cycle $a_1a_2b_1b_2$ by attaching cliques to some of its facial triangles. Each attached clique consists of new vertices whose neighborhood in the plane graph is exactly its triangle. There are no edges between distinct attached cliques.
\end{theorem}

We conclude the preliminaries with a sufficient condition for the rooted minors used in clique and dart reductions. For the case of four roots, we adapt the tree argument of~\cite[Lemma~3.1]{DNR}. There, positive rooted weight is assumed; here a degree condition takes its place.

\begin{lemma}\label{lem:dart}
Let $(B,S)$ be an internally $k$-connected graph with $k$ roots, where $0\le k\le4$. Suppose that $B$ has at least one nonroot and every nonroot has degree at least five. If $k\le3$, then $B$ contains a clique on $S$ as a minor rooted at $S$. If $k=4$, then $B$ contains a dart as a minor rooted at $S$.
\end{lemma}

\begin{proof}
For $k=0$, take the empty clique. For $k=1,2$, the result follows from the fact that every component of $B-S$ is connected and has all the roots in its boundary.

Suppose that $k=3$. Let $U$ be the vertex set of a component of $B-S$, and let $B'$ be obtained from $B[U\cup S]$ by deleting the edges between roots. The graph $B'$ is connected, internally $3$-connected, and every nonroot has degree at least five. It contains a cycle, since otherwise a nonroot of degree at least five would force at least five leaves, whereas only the three roots can be leaves. By Observation~\ref{obs:linkage}, there are three vertex-disjoint paths from $S$ to this cycle. Let $z_1,z_2,z_3$ be their ends on the cycle, indexed in cyclic order. For each $i$ modulo three, let $Q_i$ be the path ending at $z_i$, and let $R_i$ be the $z_i$--$z_{i+1}$ subpath of the cycle avoiding $z_{i+2}$. Then the sets
\[
V(Q_i)\cup(V(R_i)\setminus\{z_{i+1}\}),\qquad i=1,2,3,
\]
form the branch sets of a $K_3$ minor rooted at $S$.

We may therefore assume that $k=4$.

We may delete all edges between roots, since this changes neither the degrees of the nonroots nor internal $4$-connectivity.

We first observe that for every partition of $S$ into two pairs, there are two vertex-disjoint paths from one pair to the other. Otherwise, by Menger's theorem, a set $Z$ of at most one vertex, possibly a root, separates the two pairs. Each component of $B-(S\cup Z)$ is then adjacent to at most two roots outside $Z$, so its boundary has at most three vertices. Internal $4$-connectivity therefore forces $B-(S\cup Z)$ to be empty. Since $B$ has at least one nonroot and $|Z|\le1$, it has exactly one nonroot, of degree at most four, a contradiction.

We now proceed by induction on the number of nonroots. Suppose first that two distinct nonroots $u,w$ separate two roots from the other two. Let $S_1,S_2$ be the two separated pairs of roots. Partition the components of $B-\{u,w\}$ into two groups, putting all components that meet $S_i$ in group $i$. Components containing no root may be placed in either group. Let $V_i$ be the union of the vertex sets of the components in group $i$. For each $i\in\{1,2\}$, let $B_i=B[V_i\cup\{u,w\}]$, rooted at $S_i\cup\{u,w\}$. Every nonroot of either graph has the same neighbors as in $B$, so both graphs are internally $4$-connected and satisfy the degree condition. If one of them has a nonroot, suppose by symmetry that it is $B_1$. It has fewer nonroots than $B$, so it contains a dart as a rooted minor by induction. Take two disjoint paths joining $S_1$ to $S_2$. Each path meets $\{u,w\}$, so one meets only $u$ and the other only $w$. Let $P_u$ and $P_w$ be the segments from $u$ and $w$ to $S_2$. They lie in $B_2$ and meet the dart model only at $u$ and $w$, respectively. Extending the branch sets at $u$ and $w$ along $P_u$ and $P_w$ gives a dart minor rooted at $S$.

If neither graph has a nonroot, then $u$ and $w$ are the only nonroots of $B$, and the degree condition forces each of them to be adjacent to the other and to all four roots. Choose $s_0\in S$. Take $\{u\}$ as the free branch set, $\{s_0,w\}$ as the branch set at $s_0$, and $\{s\}$ as the branch set at each $s\in S\setminus\{s_0\}$. These sets form a model of a dart rooted at $S$.

We may therefore assume that no two nonroots separate two roots from the other two. By internal $4$-connectivity, every component of $B-S$ has all four roots in its boundary. Choose a component $C$ of $B-S$ and, for each $s\in S$, a neighbor $c_s$ of $s$ in $C$. An inclusion-minimal connected subgraph of $B[C]$ containing all the $c_s$ is a tree, and adjoining the edges $sc_s$ gives a tree whose leaves are exactly the four roots. Among all trees in $B$ whose leaves are exactly the four roots, choose one for which the central path $P$ between its branch vertices has as few edges as possible. The tree has either two branch vertices $u\ne w$ of degree three or one branch vertex $u=w$ of degree four; in the latter case $P$ is trivial. The four \emph{arms} are the paths from the roots to $P$, each stopped at its first vertex of $P$. We identify paths with their vertex sets. Let $X_1,Y_1$ be the arms ending at $u$ and $X_2,Y_2$ those ending at $w$. If $u=w$, split the four arms arbitrarily into these two pairs.

By the choice of the tree, there is no path from a vertex of an arm outside $P$ to an interior vertex $t$ of $P$ whose internal vertices avoid the tree. Indeed, let $Q_0$ be such a path, with ends $z$ on the arm and $t$ in the interior of $P$. By symmetry, the arm containing $z$ ends at $u$. Write $T_0$ for the chosen tree and $A_0$ for the $z$--$u$ segment of that arm. Delete the edges and internal vertices of $A_0$ from $T_0$ and add $Q_0$. The resulting tree has the same four leaves and central path $P[t,w]$, the $t$--$w$ subpath of $P$, which has fewer edges than $P$.

In $B-\{u,w\}$, any partition of the roots into two pairs admits a path between the pairs. For $u\ne w$ this follows from the assumption that no two nonroots separate two roots from the other two. For $u=w$ it follows from the existence of two disjoint paths between the pairs in $B$.

Let $Q$ be a shortest path in $B-\{u,w\}$ from $(X_1\cup Y_1)\setminus\{u\}$ to $(X_2\cup Y_2)\setminus\{w\}$. Its interior avoids the four arms. If $Q$ met $P$, let $t$ be its first vertex on $P$ when traversed from its end in $(X_1\cup Y_1)\setminus\{u\}$. The segment to $t$ would join an arm to an interior vertex of $P$ with all its internal vertices outside the tree, contrary to the choice of the tree. Relabel the arms so that $Q$ joins $X_1$ to $X_2$.

Let $R$ be a shortest path in $B-\{u,w\}$ from $(X_1\cup Q\cup X_2)\setminus\{u,w\}$ to $(Y_1\cup Y_2)\setminus\{u,w\}$. Its interior avoids the four arms and $Q$. Let $r$ be the end of $R$ on a $Y$-arm. The segment from $r$ to a first vertex on $P$ would contradict the choice of the tree in the same way, so $R$ avoids $P$. Exchanging indices if necessary, we may assume that its other end lies in $X_1\cup Q$ outside $X_2$. Let $q$ be the end of $Q$ on $X_2$, and let $x_i$ and $y_i$ be the roots on $X_i$ and $Y_i$, respectively, for $i=1,2$.

\begin{figure}[ht]
\centering
\begin{tikzpicture}[x=26.08bp,y=26.08bp,
  v/.style={circle,fill=black,inner sep=0pt,minimum size=3.1bp},
  root/.style={rectangle,draw,fill=white,inner sep=1.8bp}]
  \fill[black!12] (1.5,.8875) rectangle (3.5,1.1125);
  \node[root,label=left:{$x_1$}] (x1) at (0,2) {};
  \node[root,label=left:{$y_1$}] (y1) at (0,0) {};
  \node[root,label=above left:{$x_2$}] (x2) at (5,2) {};
  \node[root,label=right:{$y_2$}] (y2) at (5,0) {};
  \node[v,label=below:{$u$}] (u) at (1.5,1) {};
  \node[v] (pm) at (2.5,1) {};
  \node[v,label=below:{$w$}] (w) at (3.5,1) {};
  \node[v] (a1) at (.8125,1.5) {};
  \node[v] (b1) at (.8125,.5) {};
  \node[v,label=below:{$q$}] (a2) at (4.25,1.5) {};
  \node[v] (b2) at (4.25,.5) {};
  \node[v,label=below left:{$r$}] (s) at (4.625,.25) {};
  \draw (x1)--(a1)--(u)--(pm)--(w)--(a2)--(x2);
  \draw (y1)--(b1)--(u);
  \draw (w)--(b2)--(s)--(y2);
  \node[v] (q1) at (1.875,2.5625) {};
  \node[v] (q2) at (3,2.6875) {};
  \draw[thick,dashed] (a1) .. controls (.918,2.099) and (1.303,2.355) .. (q1)
    -- (q2) .. controls (3.688,2.566) and (4.189,2.196) .. (a2);
  \draw[thick,dotted] (q2) .. controls (4.221,2.903) and (5.687,2.423) .. (5.687,1.25)
    .. controls (5.687,.69) and (5.215,.035) .. (s);
  \node at (2.5,3.02) {$Q$};
  \node at (6.06,1.23) {$R$};
  \node at (2.5,.5) {$P$};
\end{tikzpicture}
\caption{The construction at the end of the proof of Lemma~\ref{lem:dart}. The tree consists of the four arms and the central path $P$ (shaded), which is the free branch set. The path $Q$ joins the arms of $x_1$ and $x_2$, and $R$ joins $Q$ to the arm of $y_2$.}
\label{fig:dart}
\end{figure}
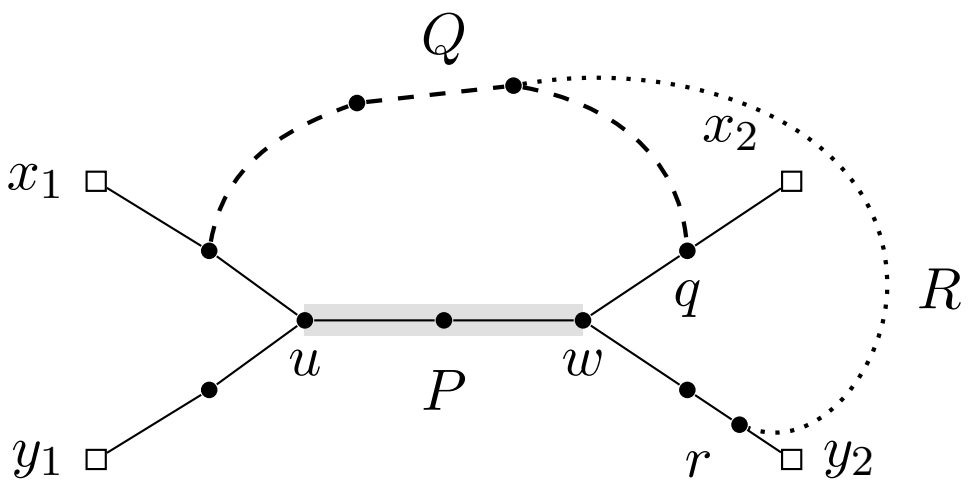

\Needspace{9\baselineskip}
Figure~\ref{fig:dart} shows the case in which $R$ joins $Q$ to $Y_2$. Take $D_0=P$ as the free branch set and use the following rooted branch sets.
\[
\begin{aligned}
D_{x_1}&=(X_1\setminus\{u\})\cup(Q\setminus\{q\})\cup(R\setminus\{r\}),\\
D_{y_1}&=Y_1\setminus\{u\},\\
D_{x_2}&=X_2\setminus\{w\},\qquad D_{y_2}=Y_2\setminus\{w\}.
\end{aligned}
\]
These sets are connected and pairwise disjoint. The four arms give the adjacencies to $D_0$. If $r\in Y_j$, then $Q$ and $R$ give the adjacencies $x_1x_2$ and $x_1y_j$, respectively. Thus the five sets form a model of a dart rooted at $S$.
\end{proof}

\section{Rooted \texorpdfstring{$K_5$}{K5} minors in separations of order five}\label{sec:orientation}

We first show that at least one closed side of a proper separation of order five contains a rooted $K_5$, assuming only that both closed sides are $4$-light. This weaker hypothesis allows us to use minimality with the reductions of Theorem~\ref{thm:reduction}, which preserve $4$-lightness but need not preserve $5$-connectivity.

\begin{lemma}\label{lem:orient-light}
Let $G$ be a graph with $\eps(G)\ge 0$ and no $\Km$ minor, and let $(X,S,Y)$ be a proper separation of order five. If both closed sides, rooted at $S$, are $4$-light, then at least one of them contains a $K_5$ minor rooted at $S$.
\end{lemma}

No connectivity assumption on $G$ is needed here. The proof of Lemma~\ref{lem:orient-light} occupies Sections~\ref{subsec:separator-cases}--\ref{subsec:proof-orient}. We call a pair consisting of a graph $G$ and a separation $(X,S,Y)$ a \emph{counterexample to Lemma~\ref{lem:orient-light}} if it satisfies the hypotheses of the lemma but not its conclusion.

\Needspace{6\baselineskip}
\subsection{The two possible separators}\label{subsec:separator-cases}

\begin{lemma}\label{lem:separator-cases}
Let $G$ and $(X,S,Y)$ form a counterexample to Lemma~\ref{lem:orient-light}, and write $r_X=\rho(X)$ and $r_Y=\rho(Y)$. Then
\begin{equation}\label{eq:separator-cases}
\begin{aligned}
&G[S]\cong K_{2,3} \quad\text{and}\quad r_X=r_Y=3,\\
&\text{or}\quad G[S]\cong\overline{K_5} \quad\text{and}\quad r_X=r_Y=6.
\end{aligned}
\end{equation}
Moreover $\eps(G)=0$, and each closed side contains a rooted $K_5-f$ for every missing edge $f$ of $G[S]$.
\end{lemma}

\begin{proof}
Since neither closed side contains a rooted $K_5$, the graph $G[S]$ is not a clique. Let $m=10-e(G[S])$ be the number of missing edges on $S$. By~\eqref{eq:sepweight}, $r_X+r_Y\ge m+2$. If a closed side contained $\overline{G[S]}$ as a minor rooted at $S$, then the edges of $G[S]$ would complete this to a $K_5$ minor rooted at $S$. By Theorem~\ref{thm:dvorak}, each of $r_X$ and $r_Y$ is therefore at most the largest $r\ge0$ with $t(r)<m$, where we put $t(0)=0$, except that weight three is possible for $m=4$ when the missing edges form a $K_2+K_3$. This gives the following upper bound $b_m$ on both $r_X$ and $r_Y$.
\[
\begin{array}{c|cccccccccc}
m   & 1 & 2 & 3 & 4 & 5 & 6 & 7 & 8 & 9 & 10\\\hline
b_m & 0 & 1 & 1 & 3 & 3 & 3 & 4 & 4 & 5 & 6
\end{array}
\]
Thus
\[
m+2\le r_X+r_Y\le 2b_m.
\]
The ten values leave only $m=4$ and $m=10$, with equality throughout. Together with the additional condition for $m=4$, this gives exactly the two cases in~\eqref{eq:separator-cases} and $\eps(G)=0$. Finally, for every missing edge $f$ of $G[S]$, the graph $\overline{G[S]}-f$ has $m-1\le t(r_X)=t(r_Y)$ edges. If $r_X=r_Y=3$, then $m-1=3$, so the exceptional graph in Theorem~\ref{thm:dvorak} does not occur. Thus Theorem~\ref{thm:dvorak} provides a model of $\overline{G[S]}-f$ rooted at $S$ in each closed side. Together with the edges of $G[S]$, this gives a $K_5-f$ minor rooted at $S$.
\end{proof}

\subsection{A minimal counterexample}\label{subsec:minimal}

Throughout Sections~\ref{subsec:minimal}--\ref{subsec:proof-orient}, we fix a counterexample $(G,(X,S,Y))$ to Lemma~\ref{lem:orient-light}, chosen to minimize first $|V(G)|$ and then $|Y|$. We let $H=G[Y\cup S]$ and $J=G[X\cup S]$, both rooted at $S$, and $r=\rho(Y)\in\{3,6\}$. Neither $H$ nor $J$ contains a $K_5$ minor rooted at $S$, and by Lemma~\ref{lem:separator-cases} each of them contains a rooted $K_5-f$ for every missing edge $f$ of $G[S]$.

The following lemma records how the minimality is used.

\begin{lemma}\label{obs:minimal}
For every $4$-light rooted minor $H'$ of $H$ with root set $S$ and fewer vertices than $H$, the following hold:
\begin{enumerate}[label=(\alph*)]
\item If every root edge of $H'$ is a root edge of $H$, then $r(H',S)<r$.
\item Otherwise, $r(H',S)\le1$.
\end{enumerate}
Moreover, neither $H$ nor $J$ contains a reducible set.
\end{lemma}

\begin{proof}
Adding to $H'$ any edge of $H[S]$ that is missing from $H'$ preserves the rooted minor relation, since the corresponding rooted branch sets are adjacent in $H$. It also preserves rooted weight and $4$-lightness. We may thus assume that $E(H[S])\subseteq E(H'[S])$. Relabel the nonroots of $H'$ so that $V(J)\cap V(H')=S$. Since $H'$ is a rooted minor of $H$, the graph $J\cup H'$ is a minor of $G$, obtained by performing the rooted minor operations on the $H$-side and leaving $J$ unchanged.

Suppose first that $r(H',S)\ge r$ and that $H'$ has no new edge between roots. Thus $H'[S]=H[S]$. The graph $J\cup H'$, with separator $S$ and strict sides $X$ and $V(H')\setminus S$, has fewer vertices than $G$ and satisfies
\[
 \eps(J\cup H')=\eps(G)+r(H',S)-r\geq0.
\]
Its two closed sides are $4$-light, and its new strict side is nonempty since $r(H',S)\ge r\ge3$. As a minor of $G$, $J\cup H'$ has no $\Km$ minor. The closed side $J$ contains no rooted $K_5$. If $(D_s:s\in S)$ were a rooted $K_5$ model in $H'$, take a rooted model $(C_x:x\in V(H'))$ of $H'$ in $H$. The sets $\bigcup_{x\in D_s}C_x$, for $s\in S$, would form a rooted $K_5$ model in $H$. Thus $J\cup H'$ is a counterexample to Lemma~\ref{lem:orient-light} with fewer vertices than $G$, a contradiction.

Suppose next that $H'$ has a new root edge $f$ and $r(H',S)\ge2$. By Theorem~\ref{thm:cdty}, $H'$ contains a $W^+$-model rooted at $S$. By Lemma~\ref{lem:separator-cases}, $J$ contains a rooted $K_5-f$, which becomes a rooted $K_5$ in $J+f$. Since $f$ is an edge of $H'$, both $J+f$ and $H'$ are subgraphs of $J\cup H'$. Observation~\ref{obs:glue} therefore gives a $\Km$ minor in $J\cup H'$, and hence in $G$, a contradiction. Thus $r(H',S)\le1$ whenever $H'$ has a new root edge.

If $H$ contained a reducible set, choose one that is inclusion-maximal. By Theorem~\ref{thm:reduction}, its reduction would be a $4$-light rooted minor $H'$ of $H$ with fewer vertices and $r(H',S)\ge r$, contradicting (a) or (b), since $r\ge3$. The same argument applies to $J$, since $r(J,S)=r$ and only the minimality of $|V(G)|$ is used.
\end{proof}

\begin{lemma}\label{cl:nested}
Every nonempty proper subset $F$ of $Y$ with $|\bd_H F|=5$ satisfies $\rho_H(F)\le1$.
\end{lemma}

\begin{proof}
Suppose that $\rho_H(F)\ge2$, and put $T=\bd_H F$. Every neighbor in $H$ of a vertex of $F$ lies in $F\cup T$. Thus each subset of $F$ has the same boundary and weight in $H[F\cup T]$ as in $H$. Hence $H[F\cup T]$, rooted at $T$, is $4$-light and has rooted weight at least two. By Theorem~\ref{thm:cdty}, it contains a $W^+$-model rooted at $T$. We will show that the new separation with separator $T$ and strict side $F$ gives a counterexample in the same graph with $|F|<|Y|$.

We claim that $H-F$ contains five vertex-disjoint $S$--$T$ paths. Consider the separation with closed sides $H-F$ and $H[F\cup T]$. Its separator $T$ has size five. The graph $H$ is $4$-light, its five original roots lie in $H-F$, and $H[F\cup T]$ contains a $W^+$-model rooted at $T$. By~\cite[Lemma~2.3]{CDTY}, applied to this separation and the $W^+$-model rooted at $T$, either $H$ contains a reducible set or there are five vertex-disjoint paths from $S$ to $F\cup T$. The former is excluded by Lemma~\ref{obs:minimal}. Truncate the five paths at their first vertices in $F\cup T$. Since $\bd_H F=T$, these vertices lie in $T$, and the truncated paths lie in $H-F$. For each $s\in S$, denote the resulting path starting at $s$ by $P_s$.

Next we show that $G-F$, rooted at $T$, is $4$-light. Let $Z$ be a nonempty set disjoint from $T$ whose boundary $W$ in $G-F$ has at most four vertices. Since $\bd_G F=T$, the set $Z$ has no neighbor in $F$, so its weight and boundary are the same in $G-F$ as in $G$. If $Z\cap S=\varnothing$, its parts in $X$ and $Y$ are anticomplete, and each has boundary contained in $W$ in its respective closed side. By $4$-lightness their weights are nonpositive and add to $\rho_G(Z)$.

Suppose now that $P=Z\cap S$ is nonempty. We use disjoint paths on each side of $S$ to bound how many vertices of $W$ lie in $X$ and in $Y$. Put $A=S\setminus(Z\cup W)$, $p=|P|$, $a=|A|$, $b_X=|W\cap X|$, $b_Y=|W\cap Y|$ and $b_S=|W\cap S|$. On the $Y$-side, the $p$ paths $P_s$ with $s\in P$ must leave $Z$. Their first vertices outside $Z$ are distinct and lie in $W\cap Y$, since all five vertices of $S$ are starting points of the disjoint paths. Thus $b_Y\ge p$. In particular, $p+b_S\le4$, so $a=5-p-b_S>0$.

On the $X$-side, choose a matching $M$ of size $\min(p,a)$ in $\overline{G[S]}$, with each edge joining $P$ to $A$. Such a matching exists since no edge of $G[S]$ joins $P$ to $A$. Since $|M|\le2$ and $\overline{G[S]}$ has at least four edges, choose $f\in E(\overline{G[S]})\setminus M$. A $K_5-f$ model in $J$ rooted at $S$ gives vertex-disjoint paths joining the ends of the edges of $M$, with interiors in $X$. Each path must leave $Z$ before reaching its end in $A$, giving $b_X\ge\min(p,a)$.

If $p\ge a$, then $|W|\ge p+a+b_S=5$, a contradiction. Hence $p<a$, so $b_X,b_Y\ge p$ and $2p+b_S\le4$. In particular, $p\le2$. If $p=2$, then $b_S=0$ and $A=S\setminus P$. There is no edge between $P$ and $A$, so $G[S]$ cannot be isomorphic to $K_{2,3}$. Thus $P$ is independent in either case of~\eqref{eq:separator-cases}.

Put $Z_X=Z\cap X$ and $Z_Y=Z\cap Y$. The boundary of $Z_X$ in $J$ has size at most $b_X+b_S+p\le|W|$, since $b_Y\ge p$. Symmetrically, the boundary of $Z_Y$ in $H$ has size at most $|W|$. Thus both pieces have nonpositive weight by $4$-lightness, with the empty set having weight zero. Their weights already count the edges from $P$ to $Z_X\cup Z_Y$. Since $P$ is independent, the additional edges incident with $P$ run from $P$ to $W$. Therefore
\[
\rho_G(Z)=\rho_J(Z_X)+\rho_H(Z_Y)+e_G(P,W)-4p\le0,
\]
since $e_G(P,W)\le p|W|\le4p$. This proves the required $4$-lightness.

Consider the proper separation $(V(G)\setminus(F\cup T),T,F)$. Both closed sides are $4$-light. If $(B_t:t\in T)$ were a rooted $K_5$ model in $H[F\cup T]$, let $t(s)\in T$ be the end of $P_s$ for each $s\in S$. Each $P_s$ meets $F\cup T$ only at $t(s)$, so the sets $B_{t(s)}\cup V(P_s)$, for $s\in S$, would form a rooted $K_5$ model in $H$. A $K_5$ minor rooted at $T$ in $G-F$ would combine with the $W^+$-model on the $F$-side to give a $\Km$ minor by Observation~\ref{obs:glue}. Thus the new separation is a counterexample to Lemma~\ref{lem:orient-light} in the same graph $G$, with $|F|<|Y|$, contrary to the choice of $Y$.
\end{proof}

\begin{lemma}\label{cl:int5}
The rooted graph $H$ is internally $5$-connected, and every vertex of $Y$ has degree at least six in $H$.
\end{lemma}

\begin{proof}
We first show that, for every $v\in Y$, the graph $H-v$ is $4$-light and $d_H(v)\ge5$. Fix $v\in Y$. If $H-v$ is not $4$-light, it has a nonempty set $Z\subseteq Y\setminus\{v\}$ with boundary of size at most four and positive weight. Since $\rho_H(Z)\ge \rho_{H-v}(Z)>0$ and $H$ is $4$-light, we have $\bd_H Z=\bd_{H-v}Z\cup\{v\}$ and $|\bd_H Z|=5$. Thus $v$ has a neighbor in $Z$, so $\rho_H(Z)=\rho_{H-v}(Z)+e_H(Z,\{v\})\ge2$, contrary to Lemma~\ref{cl:nested}. Thus $H-v$ is $4$-light. By Lemma~\ref{obs:minimal}(a),
\[
r+4-d_H(v)=r(H-v,S)<r,
\]
so $d_H(v)\ge5$.

We next prove that $H$ is internally $5$-connected. Suppose that $H$ is not internally $5$-connected. Choose a nonempty set of nonroots whose boundary has the minimum possible size $k\le4$, and let $U$ be one of its components. By minimality of $k$, we have $|\bd_H U|=k$, and every nonempty $W\subseteq U$ has $|\bd_H W|\ge k$. Every neighbor of a vertex of $U$ lies in $U\cup\bd_H U$. Thus $H[U\cup\bd_H U]$ preserves the boundary of each $W\subseteq U$ and the degree of each vertex of $U$. Rooted at $\bd_H U$, this graph is internally $k$-connected and every nonroot has degree at least five. By Lemma~\ref{lem:dart}, the graph $H[U\cup\bd_H U]$ contains a clique on $\bd_H U$ as a rooted minor if $k\le3$, and a dart as a rooted minor if $k=4$. In the latter case, the degree condition also gives $|U|\ge2$. Since $H$ is $4$-light and $|\bd_H U|\le4$, we have $\rho_H(U)\le0$. Thus $U$ is reducible, contrary to Lemma~\ref{obs:minimal}.

It remains to exclude a vertex $v\in Y$ of degree five. Suppose such a vertex exists, and let $L=H-v$ and $D=N_H(v)$. By Observation~\ref{obs:linkage}, there are five disjoint $S$--$D$ paths. If $D$ were a clique, the vertex sets of these paths would form a $K_5$ model rooted at $S$. For any missing edge $xy$ of $H[D]$, the graph $L+xy$ is a smaller rooted minor of $H$: contract $vx$ to $x$ and delete every newly created edge other than $xy$. Call $xy$ \emph{bad} if $L+xy$ is not $4$-light.

Every nonempty set of nonroots in $L$ has boundary of size at least four, and at least five if it is disjoint from $D$. Let $xy$ be bad. Choose a nonempty set $Z\subseteq Y\setminus\{v\}$ such that $|\bd_{L+xy}Z|\le4$ and $\rho_{L+xy}(Z)>0$. Internal $5$-connectivity of $H$ gives $|\bd_LZ|\ge4$. As $\bd_LZ\subseteq\bd_{L+xy}Z$ and the latter has size at most four, the two boundaries coincide and have size four. Since $L$ is $4$-light, the edge $xy$ raises the weight of $Z$ from zero to one. In particular, one endpoint, say $x$, lies in $Z$.

Since $\rho_L(Z)=0$ and $L=H-v$, we have $\rho_H(Z)=|D\cap Z|$. Also, $\bd_HZ=\bd_LZ\cup\{v\}$. Lemma~\ref{cl:nested} therefore gives
\[
1\le |D\cap Z|=\rho_H(Z)\le1.
\]
Hence $D\cap Z=\{x\}$. The edge $xy$ puts $y$ in $\bd_{L+xy}Z=\bd_LZ$. Thus, for every bad edge $xy$, after possibly exchanging $x$ and $y$, some set of nonroots of $L$ with boundary of size four contains $x$, contains no other vertex of $D$, and has $y$ in its boundary.

For $x\in D$, let $P_x$ be the union of all sets of nonroots in $L$ that have boundary of size four, contain $x$, and contain no other neighbor of $v$. Call $x$ \emph{active} if $P_x$ is nonempty. Any two sets in the union defining $P_x$ both contain $x$, so their union and their intersection have boundaries of size at least four in $L$. By~\eqref{eq:boundary-submodularity}, their union also has boundary of size four. Since this union contains $x$ and no other vertex of $D$, the family of sets defining $P_x$ is closed under union. Hence $|\bd_L P_x|=4$ whenever $x$ is active. For distinct active $x$ and $y$, suppose that $P_x\cap P_y$ is nonempty. Since this intersection is disjoint from $D$, \eqref{eq:boundary-submodularity} gives
\[
\begin{aligned}
8&=|\bd_L P_x|+|\bd_L P_y|\\
&\ge |\bd_L(P_x\cup P_y)|+|\bd_L(P_x\cap P_y)|\\
&\ge 4+5=9,
\end{aligned}
\]
a contradiction. Thus $P_x$ and $P_y$ are disjoint.

Suppose that every missing edge of $H[D]$ is bad. For $x\in D$ let $U_x=P_x$ if $x$ is active and $U_x=\{x\}$ otherwise. These five sets are pairwise disjoint, and they are pairwise adjacent: two adjacent vertices of $D$ give an edge directly, and for a missing edge $xy$, the set given above for $xy$ lies in $P_x$ or in $P_y$, so $P_x$ is adjacent to $y$ or $P_y$ is adjacent to $x$. Since each active $P_x$ has exactly four boundary vertices and is adjacent to the other four pairwise disjoint sets $U_y$, its boundary is contained in their union. At least one vertex of $D$ is active, since $D$ is not a clique. The union of $\{v\}$ with all active sets $P_x$ is then a set of nonroots whose boundary consists of the at most four inactive vertices of $D$. This contradicts the internal $5$-connectivity of $H$.

Hence some missing edge $xy$ of $H[D]$ is not bad, so $L+xy$ is $4$-light.

If $xy$ is not an edge between roots, then $r(L+xy,S)=r$, contradicting Lemma~\ref{obs:minimal}(a). Otherwise, $xy$ is a new root edge and $r(L+xy,S)=r-1\ge2$, contradicting Lemma~\ref{obs:minimal}(b).
\end{proof}

\begin{lemma}\label{cl:Hf}
\begin{enumerate}[label=(\alph*)]
\item The graph $H[Y]$ is connected, and each vertex of $S$ has at least two neighbors in $Y$.
\item For every missing edge $f$ of $G[S]$, the graph $H_f$ obtained from $H$ by adding all missing edges on $S$ other than $f$ is a $5$-connected minor of $G$ and contains no $K_5$ subgraph.
\item Every vertex of $Y$ has at most three neighbors in $S$.
\end{enumerate}
\end{lemma}

\begin{proof}
We first show that $H[Y]$ is connected. If it is disconnected, let $\mathcal C$ consist of the vertex sets of its components. Every $C\in\mathcal C$ has boundary $S$ by internal $5$-connectivity and satisfies $\rho_H(C)\le1$ by Lemma~\ref{cl:nested}. Since distinct components are anticomplete,
\[
r=\rho_H(Y)=\sum_{C\in\mathcal C}\rho_H(C),
\]
so $|\mathcal C|\ge r$. Recall that a vertex cover of a graph is a set of vertices meeting every edge. Let $R_0$ be a minimum vertex cover of $\overline{G[S]}$. Its size is three if $G[S]\cong K_{2,3}$ and four if $G[S]\cong\overline{K_5}$. In either case $|R_0|\le r$, so choose distinct $C_s\in\mathcal C$ for $s\in R_0$. Since $R_0$ is a vertex cover of $\overline{G[S]}$, the vertices of $S\setminus R_0$ form a clique in $G$. Moreover, each $C_s$ is adjacent to every root. Hence the sets $\{s\}\cup C_s$ for $s\in R_0$ and $\{s\}$ for $s\in S\setminus R_0$ form a $K_5$ model rooted at $S$, a contradiction.

Every root has a neighbor in $Y$, since $\bd_HY=S$. Suppose that some root $s$ has a unique neighbor $z$ in $Y$. Put $F=Y\setminus\{z\}$. Since $r\ge3$ and a singleton $Y$ has weight at most one, $F$ is nonempty. Now $\bd_HF\subseteq(S\setminus\{s\})\cup\{z\}$, so internal $5$-connectivity gives $|\bd_HF|=5$. But
\[
\rho_H(F)=r+4-d_S(z)\ge r-1\ge2,
\]
contrary to Lemma~\ref{cl:nested}.

For a missing edge $f=pq$, we also write $H_{pq}$ for $H_f$. The rooted $K_5-f$ model in $J$ yields $H_f$ as a minor of $G$, after contracting its branch sets, deleting unused vertices of $J$, and deleting the edge $f$ if necessary. It has $4|Y|+r+9$ edges, so $\eps(H_f)=r-3\ge 0$.

Suppose that $H_f$ has a separating set $W$ of at most four vertices. By internal $5$-connectivity, every component of $H_f-W$ contains a root. Since $H_f[S]$ is the complete graph on $S$ with the edge $pq$ deleted and $H_f-W$ is disconnected, we have $S\setminus W=\{p,q\}$. Thus $W$ contains the other three roots, and it also contains a vertex $z\in Y$ since $H[Y]$ is connected.

For $t\in\{p,q\}$, let $\mathcal C_t$ be the family of vertex sets of components of $H[Y\setminus\{z\}]$ adjacent to $t$, and put $Y_t=\bigcup_{U\in\mathcal C_t}U$. The vertex set of each component belongs to exactly one family: it has a neighbor in $S\setminus W$, and neighbors at both $p$ and $q$ would connect them in $H_f-W$. Both families are nonempty because each of $p,q$ has at least two neighbors in $Y$. Each member of $\mathcal C_p$ has boundary contained in $(S\setminus\{q\})\cup\{z\}$, and internal $5$-connectivity forces equality. Similarly, each member of $\mathcal C_q$ has boundary $(S\setminus\{p\})\cup\{z\}$. These are also the boundaries of $Y_p$ and $Y_q$, respectively, so Lemma~\ref{cl:nested} gives $\rho_H(Y_p)\le1$ and $\rho_H(Y_q)\le1$. Consequently,
\[
r=\rho_H(Y_p)+\rho_H(Y_q)+d_S(z)-4\le1+1+5-4=3.
\]
Since $r\in\{3,6\}$, equality holds, so $r=3$ and $d_S(z)=5$. By~\eqref{eq:separator-cases}, $G[S]\cong K_{2,3}$, so $S\setminus\{p\}$ contains two nonadjacent vertices $i,j$. Choose a model $(B_t:t\in S)$ of $K_5-ij$ in $J$ rooted at $S$, and choose $U_q\in\mathcal C_q$ and $U_p\in\mathcal C_p$. Since $i\in\bd_H U_q$, the set $B_i\cup U_q$ is connected. The seven sets $B_i\cup U_q$, $B_t$ for $t\in S\setminus\{i\}$, $\{z\}$ and $U_p$ are pairwise disjoint because $U_p$ and $U_q$ are distinct components of $H[Y\setminus\{z\}]$ and all the $B_t$ lie in $X\cup S$. The five sets containing roots are pairwise adjacent, with the adjacency between $B_i\cup U_q$ and $B_j$ supplied by an edge from $U_q$ to $j$. The set $\{z\}$ is adjacent to all five, and $U_p$ is adjacent to $\{z\}$ and to the four sets containing roots in $S\setminus\{q\}$. Thus the seven sets have at least $10+5+1+4=20$ adjacencies and form a $\Km$ model. This contradiction shows that $H_f$ is $5$-connected.

By Lemma~\ref{lem:noK5}, applied to $H_f$, the graph $H_f$ contains no $K_5$ subgraph. Suppose that some vertex of $Y$ has at least four neighbors in $S$. Choose four of them and let $f$ be a missing edge at the fifth root, which exists in both cases of~\eqref{eq:separator-cases}. In $H_f$ the four chosen roots are pairwise adjacent, so together with the vertex they form a $K_5$, a contradiction.
\end{proof}

Let $H^+$ be obtained from $H$ by making $S$ a clique. By internal $5$-connectivity, $H^+$ is $5$-connected. By Lemmas~\ref{cl:int5} and~\ref{cl:Hf}(a), every nonroot has degree at least six, while each root has at least two neighbors in $Y$. Thus $\delta(H^+)\ge6$. Moreover, by Lemma~\ref{cl:Hf}(c), every vertex of $Y$ has at most three neighbors in $S$, and hence at least three in $Y$; thus $|Y|\ge4$.

\begin{lemma}\label{cl:sides3}
Every strict side of a proper separation of order five of $H^+$ has at least three vertices.
\end{lemma}

\begin{proof}
Since $H[Y]$ is connected by Lemma~\ref{cl:Hf}(a), $S$ is not a $5$-separator of $H^+$. As $S$ is a clique in $H^+$, every proper separation $(F,T,F')$ of order five has a strict side, say $F$, which is a nonempty proper subset of $Y$. Since $F$ contains no root, its boundary and weight are unchanged from $H$. Hence $\rho_{H^+}(F)=\rho_H(F)\leq 1$ by Lemma~\ref{cl:nested}. Neither strict side is a single vertex, since the minimum degree is at least six.

Suppose that one strict side has exactly two vertices. Since $\delta(H^+)\ge6$, these vertices are adjacent to each other and to all five vertices of $T$, so this side has weight three. As $\rho_H(F)\le1$, it must be $F'$. Since $\eps(H^+)=r-2$, equation~\eqref{eq:sepweight} applied to $H^+$ gives
\[
r+10-e(H^+[T])=3+\rho_{H^+}(F)\le 4 .
\]
Since $r\ge3$ and $e(H^+[T])\le10$, we obtain $r=3$ and $e(H^+[T])\ge9$.

Since $r=3$, we have $G[S]\cong K_{2,3}$. Thus $\overline{G[S]}$ has no vertex cover of size at most two, so there is a missing edge $f=ab$ of $G[S]$ with neither end in $F'$. Since $F$ contains no root, $a,b\in T$. The two vertices of $F'$ are adjacent to each other and to all of $T$ in $H_f=H^+-f$. If $U$ is the vertex set of a component of $H^+[F]$, then $\bd_{H_f}U=\bd_{H^+}U=T$. In $H_f$, take $U\cup\{a\}$ at $a$, the singleton $\{t\}$ at each $t\in T\setminus\{a\}$, and the two singleton sets from $F'$. Since $U$ is adjacent to every vertex of $T$, the branch set $U\cup\{a\}$ is adjacent to $\{b\}$, recovering the deleted edge $ab$. All other edges of $H^+[T]$ are preserved. Thus the five sets containing the vertices of $T$ form a model of $H^+[T]$ rooted at $T$. The seven sets have at least $9+10+1=20$ adjacencies, which gives a $\Km$ minor in $H_f$ and hence in $G$.
\end{proof}

\subsection{Contractible edges}\label{subsec:contractible}

The following crossing lemma will allow us to find $5$-contractible edges by choosing an inclusion-minimal strict side.

\begin{lemma}\label{cl:crossing}
Let $K$ be a $5$-connected graph in which every strict side of a proper separation of order five has at least three vertices. Let $F$ be such a strict side, and let $uv$ be an edge with $v\in F$ that is not $5$-contractible. Then some strict side of a proper separation of order five is properly contained in $F$.
\end{lemma}

\begin{proof}
Let $S_0=\bd_K F$ and $R=V(K)\setminus(F\cup S_0)$. Since $uv$ is not $5$-contractible, Observation~\ref{obs:contractible} gives a proper separation $(P,T,Q)$ of order five with $u,v\in T$. Put
\[
a=|F\cap T|,\quad b=|S_0\cap T|,\quad c=|R\cap T|,\quad p=|S_0\cap P|,\quad q=|S_0\cap Q|.
\]
If $F\cap P$ and $R\cap Q$ are both nonempty, then $|\bd_K(F\cap P)|\le a+b+p$ and $|\bd_K(R\cap Q)|\le c+b+q$. Each of these boundaries separates the two sets, so each has size at least five. The upper bounds sum to ten, so both boundaries have size five. Thus $F\cap P$ is a strict side properly contained in $F$, since $v\in F\cap T$. The case where $F\cap Q$ and $R\cap P$ are both nonempty is symmetric.

Assume now that $F\cap P=\varnothing$ or $R\cap Q=\varnothing$, and that $F\cap Q=\varnothing$ or $R\cap P=\varnothing$. If $F$ meets both $P$ and $Q$, then $R\subseteq T$, so $c\ge3$ and $a+b\le2$. But $|\bd_K(F\cap P)|+|\bd_K(F\cap Q)|\le(a+b+p)+(a+b+q)=5+2a+b\le9$, a contradiction. Hence $F$ meets at most one of $P,Q$, and so does $R$ by symmetry. They cannot meet different ones, so we may assume $Q\subseteq S_0$. Then $q\ge3$. If $F\cap P$ is nonempty, then $|\bd_K(F\cap P)|\le a+5-q$, so $a\ge q\ge3$. Otherwise $a=|F|\ge3$. By symmetry $c\ge3$, contradicting $a+c\le|T|=5$.
\end{proof}

\Needspace{4\baselineskip}
\subsection{Proof of Lemma~\ref{lem:orient-light}}\label{subsec:proof-orient}

The following local rooted-minor lemma is proved in Appendix~\ref{app:local}.

\begin{lemma}\label{lem:local}
Let $L$ be a graph on $d\in\{6,7,8\}$ vertices with $\delta(L)\ge 4$, and let $L^+$ be obtained from $L$ by adding a vertex $h$ adjacent to all of $V(L)$. Then $L^+$ contains a $K_5$ minor rooted at any five vertices of $L$.
\end{lemma}

\begin{proof}[Proof of Lemma~\ref{lem:orient-light}]
Suppose that the lemma fails, and let $G$, $(X,S,Y)$, $H$, $J$ and $r$ be as in Section~\ref{subsec:minimal}. We apply Lemma~\ref{cl:crossing} to $K=H^+$, whose hypothesis holds by Lemma~\ref{cl:sides3}. Suppose first that $H^+$ has a $5$-separator. Since $S$ is a clique in $H^+$, every proper separation of order five has a strict side containing no root. Choose such a strict side $F$ that is inclusion-minimal. By Lemma~\ref{cl:crossing}, every edge incident with a vertex of $F$ is $5$-contractible. Since $F$ is a nonempty proper subset of $Y$, Lemma~\ref{cl:nested} gives $\rho_{H^+}(F)=\rho_H(F)\le1$. Also, $5$-connectivity gives $e_{H^+}(F,\bd_{H^+}F)\ge5$. Thus~\eqref{eq:degsum} yields
\[
\sum_{v\in F} d_{H^+}(v)\le 8|F|-3,
\]
so some vertex of $F$ has degree at most seven. If $H^+$ has no $5$-separator, then every edge is $5$-contractible. Since every root has at least two neighbors in $Y$, we have $e_{H^+}(Y,S)\ge10$. Thus~\eqref{eq:degsum} gives
\[
\sum_{v\in Y} d_{H^+}(v)\le 8|Y|+2r-10 .
\]
Since $|Y|\ge4$, some nonroot therefore has degree at most seven if $r=3$, and at most eight if $r=6$. In both cases we obtain a nonroot $v$ of degree at most seven if $r=3$, and at most eight if $r=6$, all of whose incident edges are $5$-contractible in $H^+$.

We next find an edge $uv$ of $H$ whose ends have at most three common neighbors in $H$. Suppose instead that every edge at $v$ lies in at least four triangles of $H$. Then $H[N_H(v)]$ has minimum degree at least four. Since $6\le d_H(v)\le8$, the hypotheses of Lemma~\ref{lem:local} are satisfied, with $v$ as the universal vertex. By Observation~\ref{obs:linkage}, there are five disjoint $S$--$N_H[v]$ paths. Their ends lie in $N_H(v)$: none is $v$, since $v$ is not a root and a path reaching $v$ meets $N_H(v)$ first. By Lemma~\ref{lem:local}, choose a $K_5$ model in $H[N_H[v]]$ rooted at these five ends. Add the vertices of each path to the branch set containing its end in $N_H(v)$. Since the paths are vertex-disjoint and each meets $N_H[v]$ only at that end, the resulting branch sets form a $K_5$ model rooted at $S$, a contradiction. Hence the required edge $uv$ exists, and it is $5$-contractible in $H^+$.

Let $\tau=|N_H(u)\cap N_H(v)|\le3$ and label the vertex obtained by contracting $uv$ by $u$. Put $k=|E((H/uv)[S])\setminus E(H[S])|$ and $r'=r(H/uv,S)$. The contraction removes one nonroot and loses $1+\tau$ edges. The $k$ new root edges are excluded from the rooted weight, so $r'=r+4-(1+\tau)-k=r+3-\tau-k$. Adding all missing edges on $S$ to $H/uv$ gives $H^+/uv$, which is $5$-connected. Hence $H/uv$ is internally $5$-connected and in particular $4$-light. If $k=0$, then $r'\ge r$, contrary to Lemma~\ref{obs:minimal}(a). Thus $u\in S$ and, by Lemma~\ref{cl:Hf}(c), $1\le k\le d_S(v)-1\le2$. By Lemma~\ref{obs:minimal}(b),
\[
1\ge r'=r+3-\tau-k\ge r-k\ge r-2.
\]
Since $r\in\{3,6\}$, equality holds throughout, giving $r=3$, $k=2$, and $\tau=3$. Thus $v$ is adjacent to $u$ and to two further roots not adjacent to $u$.

Since $G[S]\cong K_{2,3}$, this means that $u$ and these two roots form the independent set $\{c_1,c_2,c_3\}$ of size three in $G[S]$; let $a,b$ be the other two roots. Recall that $d_H(v)\le 7$ in this case. Suppose that each of $vc_1$, $vc_2$ and $vc_3$ lies in at least three triangles of $H$. Put $U=N_H(v)\setminus\{c_1,c_2,c_3\}$ and $A_i=N_H(c_i)\cap U$ for $i\in\{1,2,3\}$. The vertices $c_1,c_2,c_3$ are pairwise nonadjacent, so $|A_i|\ge 3$ for each $i$. Since $|U|\le 4$, counting the union of the three complements in $U$ gives
\[
 |A_1\cap A_2\cap A_3|\ge |A_1|+|A_2|+|A_3|-2|U|\ge 9-8=1.
\]
Choose $t\in A_1\cap A_2\cap A_3$. Since $c_1,c_2,c_3$ form a triangle in $H_{ab}$, the vertices $v,t,c_1,c_2,c_3$ induce a $K_5$, contrary to Lemma~\ref{cl:Hf}(b). Hence one of these three edges lies in at most two triangles. It is $5$-contractible in $H^+$. Contracting it creates exactly two new edges between roots, since $v$ is adjacent to all three vertices of the independent set $\{c_1,c_2,c_3\}$ and to no other root. The resulting rooted weight is at least $3+3-2-2=2$, again contrary to Lemma~\ref{obs:minimal}(b). This completes the proof of Lemma~\ref{lem:orient-light}.
\end{proof}

\subsection{Consequences for \texorpdfstring{$5$}{5}-connected graphs}

\begin{lemma}\label{lem:orient}
Let $G$ be a $5$-connected graph with $\eps(G)\ge 0$ and no $\Km$ minor, and let $(X,S,Y)$ be a proper separation of order five. Then exactly one of $G[X\cup S]$ and $G[Y\cup S]$ contains a $K_5$ minor rooted at $S$, and the strict side of the other is light.
\end{lemma}

\begin{proof}
By Lemma~\ref{lem:noK5}, $S$ is not a clique, so~\eqref{eq:sepweight} gives
\[
\rho(X)+\rho(Y)\ge3.
\]
Both closed sides are $4$-light by $5$-connectivity, so Lemma~\ref{lem:orient-light} gives a rooted $K_5$ on at least one side, say $G[X\cup S]$. If $\rho(Y)\ge2$, Theorem~\ref{thm:cdty} and Observation~\ref{obs:glue} yield a $\Km$ minor, a contradiction. Thus $\rho(Y)\le1$. If $G[Y\cup S]$ also contained a rooted $K_5$, the same argument would give $\rho(X)\le1$, contradicting $\rho(X)+\rho(Y)\ge3$. Therefore exactly one closed side contains a rooted $K_5$, and the other strict side is light.
\end{proof}

\begin{lemma}\label{lem:twocomp}
Let $G$ be as in Lemma~\ref{lem:orient}, and let $S$ be a $5$-separator of $G$. Then $G-S$ has exactly two components, exactly one of which is light; call it $F$ and the other $D$. Moreover, $G[S]$ contains no $K_4$, and
\[
\rho(D)\ge 11-e(G[S])+\eps(G).
\]
\end{lemma}

\begin{proof}
Every component of $G-S$ is adjacent to all five vertices of $S$. Suppose that $G-S$ has $k\ge3$ components. For each component $C$ of $G-S$, the closed side $G[C\cup S]$ contains no $K_5$ minor rooted at $S$, since two other components would provide the free branch sets of a $\Km$ model. By Lemma~\ref{lem:orient}, every component is therefore light. Put $m=10-e(G[S])$. Since distinct components of $G-S$ are anticomplete, summing their weights gives
\[
k\ge\sum_C\rho(C)=m+2+\eps(G)\ge m+2.
\]
Let $R_0$ be a minimum vertex cover of $\overline{G[S]}$, so that $|R_0|\le m\le k-2$. Choose distinct components $C_s$ of $G-S$ for $s\in R_0$, and put $B_s=\{s\}\cup V(C_s)$ for $s\in R_0$ and $B_s=\{s\}$ for $s\in S\setminus R_0$. Since $S\setminus R_0$ is a clique in $G$ and every component is adjacent to every root, these sets form a $K_5$ model rooted at $S$. Two unused components, taken as free branch sets, are adjacent to all five sets, so the seven sets form a $\Km$ model. This contradiction gives $k=2$.

If $G[S]$ contains a $K_4$, let $t$ be the fifth root. For each component with vertex set $C$, take $C\cup\{t\}$ at $t$ and the singletons at the four clique vertices. This gives a rooted $K_5$ on both closed sides, contrary to Lemma~\ref{lem:orient}. Thus $e(G[S])\le8$. By Lemma~\ref{lem:orient}, one component $F$ is light. For the other component $D$,~\eqref{eq:sepweight} yields
\[
\rho(D)=12-e(G[S])+\eps(G)-\rho(F)
\ge11-e(G[S])+\eps(G)\ge3.
\]
Hence $D$ is heavy and $F$ is the unique light component.
\end{proof}

\section{Moving a separator of order five}\label{sec:moving}

Throughout Sections~\ref{sec:moving}--\ref{sec:completion}, let $G$ be a counterexample to Theorem~\ref{thm:main} of minimum order. Thus $G$ is $5$-connected, $\eps=\eps(G)\ge 0$, $G$ has no $\Km$ minor, and $G\not\cong\Koct$. We write $n=|V(G)|$. By Lemma~\ref{lem:noK5}, $G$ contains no $K_5$ subgraph.

\begin{lemma}\label{lem:small}
The graph $G$ has at least nine vertices. Moreover, if $G'$ is a $5$-connected minor of $G$ with fewer vertices and $\eps(G')\ge 0$, then $G'\cong\Koct$, and in particular $\eps(G')=0$.
\end{lemma}

\begin{proof}
A $5$-connected graph with nonnegative surplus has at least seven vertices. On seven vertices it has at least twenty edges and so contains $\Km$. If $n=8$, the complement of $G$ has at most four edges. A vertex cover of $\overline G$ of size at most three would leave a $K_5$ in $G$, contrary to Lemma~\ref{lem:noK5}. But at most three edges can always be covered by three vertices, as can four edges if two share an end. Thus the complement is a perfect matching, giving $G\cong\Koct$, again a contradiction. Hence $n\ge9$.

Every minor of $G$ has no $\Km$ minor. By the minimality of $G$, a smaller $5$-connected minor with nonnegative surplus must therefore be isomorphic to $\Koct$, which has surplus zero.
\end{proof}

\begin{lemma}\label{lem:moves}
Let $S$ be a $5$-separator of $G$, let $F$ and $D$ be the light and the heavy component of $G-S$, and let $x,y\in S$ be nonadjacent. Suppose that some vertex $z\in D$ meets every $x$--$y$ path with internal vertices in $D$.
\begin{enumerate}[label=(\alph*)]
\item If $x$ and $y$ both have at least two neighbors in $D$, then $D-z$ has exactly two components $P_x$ and $P_y$, with
\[
 \bd_GP_x=(S\setminus\{y\})\cup\{z\},
 \qquad
 \bd_GP_y=(S\setminus\{x\})\cup\{z\}.
\]
\item Let $R$ be a graph on $S$ containing $G[S]$ but not the edge $xy$, and suppose that $G[F\cup S]$ contains an $R$ minor rooted at $S$. If either $x$ or $y$ has a unique neighbor in $D$, or if $e(G[S])\le7$, then, after possibly exchanging $x$ and $y$, there exists $w\in D$ such that $S'=(S\setminus\{x\})\cup\{w\}$ is a $5$-separator and the component $F'$ of $G-S'$ containing $F\cup\{x\}$ is light. Moreover, $G[F'\cup S']$ contains an $R'$ minor rooted at $S'$, where $R'$ is obtained from $R$ by relabeling $x$ as $w$.
\end{enumerate}
\end{lemma}

\begin{proof}
We first prove (a). Every component $C$ of $D-z$ has boundary contained in $S\cup\{z\}$ and cannot be adjacent to both $x$ and $y$, since this would give an $x$--$y$ path avoiding $z$. By $5$-connectivity, its boundary must therefore be one of
\[
 (S\setminus\{y\})\cup\{z\},
 \qquad
 (S\setminus\{x\})\cup\{z\}.
\]
Both types occur: since each of $x$ and $y$ has at least two neighbors in $D$, each still has a neighbor in $D-z$. Moreover, neither type can occur twice. Otherwise, deleting their common boundary would leave those two components and a further component containing $F$, contrary to Lemma~\ref{lem:twocomp}. This proves (a).

For (b), fix a model $(B_s:s\in S)$ of $R$ rooted at $S$ in $G[F\cup S]$. Suppose first that $x$, say, has a unique neighbor $w$ in $D$. Let $F'=F\cup\{x\}$ and $S'=(S\setminus\{x\})\cup\{w\}$. The set $F'$ is connected since $x$ has a neighbor in $F$, and $\bd_G F'\subseteq S'$. Since $D$ is heavy, $|D|\ge2$ and hence $D\setminus\{w\}\ne\varnothing$. By $5$-connectivity, $\bd_G F'=S'$, so $S'$ is a $5$-separator and $F'$ is a component of $G-S'$. Since $x$ and $y$ are nonadjacent, we have $d_S(x)\le3$, and therefore
\[
\rho(F')=\rho(F)+d_S(x)+1-4\le 1 .
\]
Since $xw$ is an edge and $w\in D$ lies outside the old model, the sets $B'_w=B_x\cup\{w\}$ and $B'_s=B_s$ for $s\in S\setminus\{x\}$ form a model of $R'$ rooted at $S'$ in $G[F'\cup S']$.

Suppose next that $x$ and $y$ both have at least two neighbors in $D$ and that $e(G[S])\le7$. Let $P_x$ and $P_y$ be as in (a), and put $w=z$. Since $D=P_x\cup P_y\cup\{z\}$, counting the edges incident with these sets gives
\[
\rho(D)=\rho(P_x)+\rho(P_y)+d_S(z)-4.
\]
Since $e(G[S])\le7$, we have $\rho(D)\ge4$ by Lemma~\ref{lem:twocomp}. Since $d_S(z)\le5$, we obtain
\[
\rho(P_x)+\rho(P_y)\ge3.
\]
By symmetry, we may take $P_y$ to satisfy $\rho(P_y)\ge2$. With $S'=(S\setminus\{x\})\cup\{z\}$, the two components of $G-S'$ are $P_y$ and $F'=F\cup\{x\}\cup P_x$. Since $P_y$ is heavy, Lemma~\ref{lem:twocomp} implies that $F'$ is light.

Since $P_x$ is connected and adjacent to both $x$ and $z$, choose an $x$--$z$ path $Q$ with internal vertices in $P_x$. Take $B'_z=B_x\cup V(Q)$ and $B'_s=B_s$ for $s\in S\setminus\{x\}$. All vertices added to $B_x$ lie outside the old model, so these sets form a model of $R'$ rooted at $S'$ in $G[F'\cup S']$.
\end{proof}

\begin{lemma}\label{lem:moving}
Let $S$ be a $5$-separator of $G$, and let $F$ and $D$ be the light and the heavy component of $G-S$.
\begin{enumerate}[label=(\alph*)]
\item $G[F\cup S]$ does not contain, as a minor rooted at $S$, a $K_5$ with at most two independent edges deleted.
\item $e(G[S])\le 6$, and $G[S]$ contains no $4$-cycle.
\item The graph $G[F\cup S]$ contains no $K_{3,3}$ subgraph.
\end{enumerate}
\end{lemma}

\begin{proof}
By Lemmas~\ref{lem:orient} and~\ref{lem:twocomp}, $G[F\cup S]$ contains no $K_5$ minor rooted at $S$. Let $R$ be a graph on $S$ whose missing edges form a nonempty matching, and suppose that $G[F\cup S]$ contains $R$ as a minor rooted at $S$. Since adding the edges of $G[S]$ to $R$ preserves the rooted minor and cannot make $R$ complete, we may assume that $R$ contains $G[S]$. Fix a model $(B_s:s\in S)$ of $R$ rooted at $S$. Let $G'$ be obtained from $G[D\cup S]$ by adding the edges of $R$ missing from $G[S]$. To obtain $G'$, delete the vertices of $F$ outside the model, contract each $B_s$ to $s$, and delete any extra edges on $S$. Thus $G'$ is a minor of $G$ with fewer vertices. The replacement deletes the $4|F|+\rho(F)$ edges incident with $F$ and adds $e(R)-e(G[S])$ edges on $S$. Hence
\begin{equation}\label{eq:gain}
\eps(G')-\eps(G)=e(R)-e(G[S])-\rho(F).
\end{equation}
Suppose that $G'$ is not $5$-connected. Since $D$ is heavy, it has at least two vertices, so $|V(G')|\ge7$. Let $W$ be a separating set of $G'$ with $|W|\le4$. Every component of $G'-W$ contains a vertex of $S\setminus W$, since otherwise it would also be separated from $F$ in $G-W$. Consequently, $R[S\setminus W]$ is disconnected. If $|S\setminus W|\ge3$, then $R[S\setminus W]$ is connected because the missing edges of $R$ are pairwise independent. Thus $S\setminus W=\{x,y\}$, and $xy$ is missing in $R$.

The set $W$ contains a vertex of $D$, since $D$ is connected and both $x$ and $y$ have a neighbor in $D$. As $W$ already contains the other three roots, $W=(S\setminus\{x,y\})\cup\{z\}$ for some $z\in D$. In particular, every $x$--$y$ path with internal vertices in $D$ meets $z$.

We first exclude a rooted $K_5$ minus one edge. Suppose that there is a $5$-separator $S$ with light component $F$ such that $G[F\cup S]$ contains such a minor rooted at $S$. Choose such a pair $(S,F)$ maximizing $|F|$, and form $R$ and $G'$ from a corresponding rooted model as above. If $e(G[S])\le7$, then~\eqref{eq:gain} gives $\eps(G')-\eps(G)\ge9-7-1=1$, so $G'$ is not $5$-connected by Lemma~\ref{lem:small}. Let $xy$ be the missing edge of $R$. The preceding argument gives a vertex $z\in D$ meeting every $x$--$y$ path with internal vertices in $D$. Lemma~\ref{lem:moves}(b) then gives a larger light component whose closed side contains the required rooted minor, contrary to maximality.

It remains to consider $e(G[S])=8$. By Lemma~\ref{lem:twocomp}, $G[S]$ contains no $K_4$. Its two missing edges are therefore independent, since deleting a common endpoint would leave a $K_4$. Denote them by $xy$ and $pq$. Write $S=\{x,y,p,q,s\}$. The sets $F\cup\{p\}$ and $\{t\}$ for $t\in S\setminus\{p\}$ form a model of $K_5-xy$ rooted at $S$. Similarly, the sets $F\cup\{x\}$ and $\{t\}$ for $t\in S\setminus\{x\}$ form a model of $K_5-pq$ rooted at $S$. For $f\in\{xy,pq\}$, obtain $G_f$ from $G[D\cup S]$ by adding all missing edges on $S$ except $f$. Each $G_f$ is a minor of $G$ by the corresponding rooted model above, and~\eqref{eq:gain} gives $\eps(G_f)\ge\eps+9-8-1\ge0$. If either graph is $5$-connected, it is isomorphic to $\Koct$ by Lemma~\ref{lem:small}. By symmetry, suppose $G_{xy}\cong\Koct$. Its complement is a perfect matching containing $xy$, so the other three missing edges are $pp',qq',ss'$ with $p',q',s'\in D$. Passing from $G_{xy}$ to $G_{pq}$ adds $xy$ and deletes $pq$. Thus the missing edges of $G_{pq}$ are $pq,pp',qq',ss'$.

Contract $ps'$ in $G_{pq}$ to obtain a vertex $c$. Of the four missing edges $pq,pp',qq',ss'$ of $G_{pq}$, only $qq'$ has neither end in $\{p,s'\}$. Since $p$ and $s'$ have no common non-neighbor distinct from themselves, $c$ is adjacent to every other vertex. Thus $G_{pq}/ps'$ is isomorphic to $\Km$, a contradiction.

This rules out either replacement being isomorphic to $\Koct$. Thus neither $G_{xy}$ nor $G_{pq}$ is $5$-connected. Hence there are vertices $z,z'\in D$ meeting every $x$--$y$ path and every $p$--$q$ path with internal vertices in $D$, respectively. If both $x$ and $y$ have at least two neighbors in $D$, Lemma~\ref{lem:moves}(a) gives $P_x$ and $P_y$, each adjacent to both $p$ and $q$. These components give two internally disjoint $p$--$q$ paths, contradicting the choice of $z'$. Otherwise one of $x,y$ has a unique neighbor in $D$, and Lemma~\ref{lem:moves}(b), applied to the rooted $K_5-xy$ model constructed above, gives a larger light component whose closed side contains a rooted $K_5$ minus one edge, contradicting the choice of $F$. Hence, for every $5$-separator $S$ with light component $F$, the graph $G[F\cup S]$ contains no $K_5$ minus one edge as a minor rooted at $S$.

We now use this exclusion to strengthen the bound $e(G[S])\le8$ to $e(G[S])\le6$. If $e(G[S])=8$, choose a root $t$ incident with a missing edge. If $e(G[S])=7$, choose a root $t$ incident with two missing edges, which exists because three edges on five vertices cannot be pairwise disjoint. In each case the branch set $F\cup\{t\}$ at $t$ and the singleton sets at the other roots form a model of $K_5$ minus one edge rooted at $S$. Hence $e(G[S])\le 6$ for every $5$-separator $S$.

We now exclude a rooted $K_5$ minus two independent edges. Suppose that there is a $5$-separator $S$ with light component $F$ such that $G[F\cup S]$ contains such a minor rooted at $S$. Choose such a pair $(S,F)$ maximizing $|F|$, and form $R$ and $G'$ from a corresponding rooted model as above. The graph $R$ has exactly eight edges, since any additional edge would give the rooted $K_5$ minus one edge just excluded. As $e(G[S])\le6$ and $\rho(F)\le1$, equation~\eqref{eq:gain} gives
\[
\eps(G')\ge\eps(G)+8-6-1\ge1.
\]
If $G'$ were $5$-connected, Lemma~\ref{lem:small} would imply $G'\cong\Koct$, which has surplus zero, a contradiction. As above, a separating set of $G'$ gives a vertex of $D$ meeting all paths through $D$ between two nonadjacent roots. Since $e(G[S])\le6$, Lemma~\ref{lem:moves}(b) again gives a larger light component whose closed side contains a rooted model of $R$ with its roots relabeled. This contradicts the choice of $F$ and proves (a). Now let $S$ be any $5$-separator, with light component $F$. If $G[S]$ contains a $4$-cycle $s_1s_2s_3s_4s_1$, let $t$ be the fifth root. Among the five branch sets $F\cup\{t\}$, $\{s_1\}$, $\{s_2\}$, $\{s_3\}$, and $\{s_4\}$, every two are adjacent except possibly the two pairs $(\{s_1\},\{s_3\})$ and $(\{s_2\},\{s_4\})$. This gives the excluded rooted minor. Together with the bound $e(G[S])\le6$, this proves (b).

For (c), suppose that $G[F\cup S]$ contains a $K_{3,3}$ subgraph $K$. By $5$-connectivity and Menger's theorem there are five disjoint $S$--$V(K)$ paths. They lie in $G[F\cup S]$, since a path entering $D$ would have to meet $S$ again before reaching $K$. Let $a$ be the vertex of $K$ missed by the paths and choose a neighbor $b$ of $a$ in $K$. The set $\{a,b\}$ and the four singletons at the other vertices of $K$ form a model of $K_5$ with two independent edges deleted, rooted at the five path ends. Add the vertices of each path to the branch set containing its end in $K$. The paths are vertex-disjoint and meet $K$ only at their ends, so the resulting model is rooted at $S$, contrary to (a).
\end{proof}

\section{Excluding neighborhoods isomorphic to \texorpdfstring{$K_{2,2,2}$}{K2,2,2}}\label{sec:octahedron}

We first exclude an octahedral neighborhood, then derive a restriction on $5$-connected contractions.

\begin{lemma}\label{lem:octa}
No vertex of $G$ has degree six and a neighborhood inducing $K_{2,2,2}$.
\end{lemma}

\begin{proof}
Suppose that $v$ is a vertex of degree six whose neighborhood induces $K_{2,2,2}$. Let $T=N_G(v)$, let $I_1,I_2,I_3$ be the three pairs of nonadjacent vertices of $T$, and put $A=V(G)\setminus N_G[v]$. By Lemma~\ref{lem:small}, $|A|=n-7\ge 2$.

By $5$-connectivity, every component $C$ of $G[A]$ has at least five neighbors in $T$. If it had exactly five, these neighbors would form a $5$-separator and would contain two of the pairs $I_1,I_2,I_3$ in full. Those two pairs induce a $4$-cycle, contrary to Lemma~\ref{lem:moving}(b). Hence every component of $G[A]$ is adjacent to all six vertices of $T$.

\begin{claim}\label{cl:P}
There are no disjoint nonempty connected sets $U,V\subseteq A$ and distinct $i,j\in\{1,2,3\}$ such that $U$ is adjacent to both vertices of $I_i$ and $V$ is adjacent to both vertices of $I_j$.
\end{claim}

\begin{proof}
Otherwise, writing $I_\ell=\{p_\ell,p'_\ell\}$ and $\{i,j,k\}=\{1,2,3\}$, the seven sets $U\cup\{p_i\}$, $V\cup\{p_j\}$, $\{p'_i\}$, $\{p'_j\}$, $\{p_k\}$, $\{p'_k\}$ and $\{v\}$ would form a $\Km$ model.
\end{proof}

Since every component of $G[A]$ is adjacent to all of $T$, two distinct components would contradict Claim~\ref{cl:P}. Thus $G[A]$ is connected. Since $G[T\cup\{v\}]$ has eighteen edges, $\rho(A)=\eps+2\ge2$.

For each $i\in\{1,2,3\}$, put $T_i=T\setminus I_i$ and let $Q_i$ be obtained from $G[A\cup T_i]$ by deleting the edges with both ends in $T_i$. Let $\{j,k\}=\{1,2,3\}\setminus\{i\}$. By Claim~\ref{cl:P}, $Q_i$ has no two vertex-disjoint paths, one joining the two vertices of $I_j$ and the other joining the two vertices of $I_k$: their interiors would be disjoint nonempty connected subsets of $A$ adjacent to both vertices of $I_j$ and $I_k$, respectively. By Theorem~\ref{thm:twopaths}, $Q_i$ is a spanning subgraph of a graph obtained by attaching cliques to facial triangles of a plane graph $\Gamma_i$ drawn in a disc. The four vertices of $T_i$ appear on its boundary, with the vertices of $I_j$ alternating with those of $I_k$.

We call this the \emph{$i$-th representation}. For each attached clique with set $C$ of new vertices, call the vertex sets of the components of $G[C]$ its \emph{attached pieces}. Let $\mathcal U_i$ be the family of these pieces over all cliques attached to $\Gamma_i$. For $U\in\mathcal U_i$, let $\tau_i(U)$ be the vertex set of its attachment triangle in $\Gamma_i$.

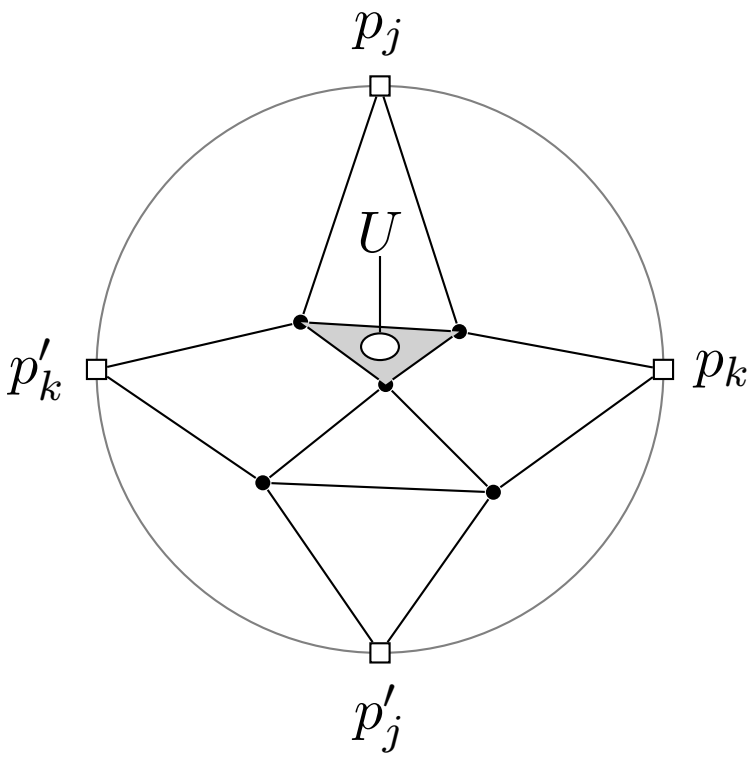
\begin{figure}[ht]
\centering
\begin{tikzpicture}[
  v/.style={circle,fill=black,inner sep=0pt,minimum size=2.82bp},
  t/.style={rectangle,draw,fill=white,inner sep=1.8bp}]
  \draw[gray] (0,0) circle (1.875);
  \node[t,label=above:{$p_j$}] (a) at (90:1.875) {};
  \node[t,label=right:{$p_k$}] (b) at (0:1.875) {};
  \node[t,label=below:{$p'_j$}] (a2) at (270:1.875) {};
  \node[t,label=left:{$p'_k$}] (b2) at (180:1.875) {};
  \node[v] (c1) at (-.525,.3125) {};
  \node[v] (c2) at (.525,.25) {};
  \node[v] (c3) at (.0375,-.1) {};
  \node[v] (c4) at (-.775,-.75) {};
  \node[v] (c5) at (.75,-.8125) {};
  \fill[black!18] (c1.center)--(c2.center)--(c3.center)--cycle;
  \draw (c1)--(c2)--(c3)--(c1);
  \draw (a)--(c1)--(b2) (a)--(c2)--(b);
  \draw (b2)--(c4)--(c3)--(c5)--(b);
  \draw (c4)--(a2)--(c5) (c4)--(c5);
  \node[draw,ellipse,fill=white,minimum width=7.1bp,minimum height=5bp,inner sep=0pt] (U) at (0,.15) {};
  \node at (0,.91) {$U$};
  \draw (0,.75)--(U);
\end{tikzpicture}
\caption{The $i$-th representation in the proof of Lemma~\ref{lem:octa}. The four vertices of $I_j=\{p_j,p'_j\}$ and $I_k=\{p_k,p'_k\}$ occur in the cyclic order $p_j,p_k,p'_j,p'_k$ on the boundary of the disc, shown as a gray circle. The edges of the outer cycle of $\Gamma_i$ are omitted. The attached piece $U$ is represented inside the face of $\Gamma_i$ with vertex set $\tau_i(U)$. In $G$, the boundary of $U$ consists of $\tau_i(U)$ and $I_i$.}
\label{fig:octa}
\end{figure}

Let $U\in\mathcal U_i$ (see Figure~\ref{fig:octa}). Then $\bd_G U\subseteq\tau_i(U)\cup I_i$. Since $\bd_G U$ separates $U$ from $v$, it has at least five vertices, so $\bd_G U=\tau_i(U)\cup I_i$. Let $S_U=\bd_G U$ and $D_U=V(G)\setminus(U\cup S_U)$. By Lemma~\ref{lem:twocomp}, $G[D_U]$ is the other component of $G-S_U$. The closed side $G[D_U\cup S_U]$ contains $G[T\cup\{v\}]$ and hence a $K_{3,3}$ with parts $\{v\}\cup I_1$ and $I_2\cup\{t\}$, where $t\in I_3$. By Lemma~\ref{lem:moving}(c), $D_U$ is heavy, so $U$ is light by Lemma~\ref{lem:twocomp}.

We claim that attached pieces occur in at most one of the three representations. Let $U$ and $V$ be attached pieces of the $i$-th and $j$-th representations with $i\ne j$. If $U$ and $V$ are disjoint, then $U$ is adjacent to both vertices of $I_i$ and $V$ is adjacent to both vertices of $I_j$, contrary to Claim~\ref{cl:P}. If they intersect, \eqref{eq:boundary-submodularity} gives
\[
|\bd(U\cup V)|+|\bd(U\cap V)|\le|\bd U|+|\bd V|=10 .
\]
Both $U\cup V$ and $U\cap V$ are nonempty subsets of $A$. Their boundaries separate them from $v$, so $|\bd_G(U\cup V)|\ge5$ and $|\bd_G(U\cap V)|\ge5$. Hence $|\bd_G(U\cup V)|=5$. This boundary contains the four vertices of $I_i\cup I_j$, which induce a $4$-cycle, contrary to Lemma~\ref{lem:moving}(b).

Let $\mathcal U=\bigcup_i\mathcal U_i$. If $\mathcal U$ is nonempty, let $i_0$ be the unique index with $\mathcal U_{i_0}\ne\varnothing$. The members of $\mathcal U$ are pairwise disjoint and anticomplete in $G$. Pieces in one attached clique are distinct components of the subgraph of $G$ induced by its new vertices, and different attached cliques have no edges between their new vertices.

For each $U\in\mathcal U$, the five vertices of $\bd_G U=\tau_{i_0}(U)\cup I_{i_0}$ lie outside every piece. If two pieces had the same attachment triangle, deleting their common boundary would leave those two components and a component containing $v$, contrary to Lemma~\ref{lem:twocomp}.

The attached pieces prevent a direct application of Euler's formula. We therefore contract them; since they are light, this does not decrease the weight of $A$. Let $\widehat G$ be obtained from $G$ by contracting each $U\in\mathcal U$ to a vertex $u_U$. Write $\pi:V(G)\to V(\widehat G)$ for the contraction map and $A'=\pi(A)$. The map fixes $T\cup\{v\}$, and $A'$ is connected and adjacent to every vertex of $T$.

For each $U\in\mathcal U$, its five boundary vertices remain distinct and uncontracted. Contracting $U$ removes
\[
 e(G[U])+e_G(U,\bd_GU)-5
\]
edges and $|U|-1$ vertices. Thus the weight of $A$ changes by
\[
4(|U|-1)-\bigl(e(G[U])+e_G(U,\bd_GU)-5\bigr)=1-\rho_G(U).
\]
The pieces are light and pairwise anticomplete, so the changes are additive and nonnegative. Consequently,
\[
 \rho_{\widehat G}(A')
 =\rho_G(A)+\sum_{U\in\mathcal U}\bigl(1-\rho_G(U)\bigr)
 \geq\rho_G(A)\geq2.
\]
Put $r=\rho_{\widehat G}(A')$.

For each $i$, let $\widehat Q_i$ be obtained from $\widehat G[A'\cup T_i]$ by deleting the edges with both ends in $T_i$. We show that each $\widehat Q_i$ has a drawing in a disc with the four vertices of $T_i$ on its boundary, the vertices of one pair alternating with those of the other pair. If $\mathcal U=\varnothing$, then $\widehat Q_i=Q_i$ and this is the $i$-th representation. Suppose $\mathcal U\ne\varnothing$. For $i=i_0$, draw each $u_U$ in its attachment triangle in $\Gamma_i$ and join it to the three vertices of that triangle. These are exactly the edges of $\widehat Q_i$ at $u_U$, since the other two boundary vertices of $U$ lie in $I_i$. There is at most one such vertex per face. Delete any edges outside $\widehat Q_i$. For $i\ne i_0$, there are no attached pieces, so $Q_i$ has a drawing in $\Gamma_i$. In that drawing, contract a spanning tree of each $G[U]$. These contractions avoid $T_i$.

Claim~\ref{cl:P} also holds in $\widehat G$ with $A'$ in place of $A$. Disjoint connected sets in $A'$ have disjoint connected preimages in $A$, and each preimage has the same neighbors in $T$ as its image. Thus a violation in $\widehat G$ would give one in $G$.

Write
\[
 m=|A'|,\qquad e_A=e(\widehat G[A']),\qquad
 b_i=e_{\widehat G}(A',I_i).
\]
Add to the drawing of $\widehat Q_i$ the four edges joining the two pairs in $T_i$, drawing them along the boundary in their alternating order. The resulting simple connected plane graph has $m+4$ vertices and an outer facial cycle of length four. Euler's formula gives
\[
 e_A+\sum_{j\ne i}b_j+4\le 3(m+4)-7,
\]
so $e_A+\sum_{j\ne i}b_j\le3m+1$ for each $i$.
On the other hand, the definition of $r$ gives
\[
 e_A+b_1+b_2+b_3=4m+r.
\]
Subtracting the planar bound gives $b_i\geq m+r-1$ for each $i$. Summing these inequalities and using the connectivity of $A'$ gives
\[
 m-1\leq e_A\leq m-2r+3\leq m-1.
\]
Thus equality holds throughout: $r=2$, $\widehat G[A']$ is a tree, and $b_i=m+1$ for all three indices.

For each $i$, let $Z_i=\{x\in A':I_i\subseteq N_{\widehat G}(x)\}$. Since $b_i=m+1$, each $Z_i$ is nonempty. Claim~\ref{cl:P}, applied in $\widehat G$ to singletons, forces $Z_1=Z_2=Z_3=\{z\}$ for some $z$. Thus $z$ is adjacent to all six vertices of $T$. Its two edges to $I_i$ leave $m-1$ edges from $A'\setminus\{z\}$ to $I_i$. Each of these $m-1$ vertices has at most one neighbor in $I_i$, so each has exactly one.

Suppose that $\mathcal U\ne\varnothing$, and take $U\in\mathcal U$. Since $u_U$ is adjacent to both vertices of $I_{i_0}$, we must have $u_U=z$. However, $u_U$ has degree five in $\widehat G$, since its neighbors are exactly the five boundary vertices of $U$, whereas $z$ is adjacent to all six vertices of $T$. This contradiction shows that $\mathcal U=\varnothing$, so $\widehat G=G$ and $A'=A$.

Since $|A|\ge 2$, the tree $G[A]$ has a leaf $u$ distinct from $z$. By the preceding argument, $u$ has exactly one neighbor in each pair $I_i$. Together with its unique neighbor in $A$ and the fact that $u$ is not adjacent to $v$, this gives $d_G(u)=4$, contradicting the $5$-connectivity of $G$.
\end{proof}

\begin{corollary}\label{cor:contraction}
Let $A\subseteq V(G)$ be connected with $|A|\ge 2$. If $G/A$ is $5$-connected, then $\eps(G/A)<0$.
\end{corollary}

\begin{proof}
Suppose instead that $\eps(G/A)\ge 0$. By Lemma~\ref{lem:small}, the smaller minor $G/A$ is isomorphic to $\Koct$. Let $a$ be the vertex obtained by contracting $A$, and let $b$ be its unique non-neighbor in $G/A$. Since $b$ has no neighbor in $A$, the contraction leaves both its neighborhood and all edges between its neighbors unchanged. Thus $d_G(b)=6$ and $G[N_G(b)]\cong K_{2,2,2}$, contradicting Lemma~\ref{lem:octa}.
\end{proof}

\section{A weight bound for connected vertex sets}\label{sec:connected-set-bound}

The following weight bound will be used to prove that $G$ is $6$-connected.

\begin{lemma}\label{lem:connected-set-bound}
Every connected set $A\subseteq V(G)$ with $|A|\ge 2$ and $|V(G)\setminus A|\ge 7$ satisfies $\rho_G(A)\ge\eps+3$.
\end{lemma}

\begin{proof}
Suppose otherwise, and choose a connected set $A$ of maximum cardinality with $|A|\ge2$, $|V(G)\setminus A|\ge7$ and $\rho_G(A)\le\eps+2$. Let $H=G-A$, $T=\bd_G A$ and $\eta=\rho_G(A)-\eps\le 2$. Then
\begin{equation}\label{eq:eH}
e(H)=4|V(H)|-8-\eta,
\end{equation}
and $|V(H)|\ge 7$. If $H$ is $4$-connected, we shall use the contraction $G/A$ itself. Otherwise, the claim below gives a separation of order three in $H$. We shall use a rooted $K_4$ on one side to construct a smaller $5$-connected minor of positive surplus on the other.

\begin{claim}\label{cl:H3conn}
The graph $H$ is $3$-connected. Moreover, if $X$ is a separating set of $H$ with $|X|=3$, then $\eta=2$, $X$ is independent, and $H-X$ has exactly two components, each of weight one in $H$.
\end{claim}

\begin{proof}
Let $X$ be a separating set of $H$ with $k\le 3$ vertices, where we allow $X=\emptyset$ if $H$ is disconnected. Every component $C$ of $H-X$ meets $T$, since otherwise $X$ would separate $G$. Hence $A\cup C$ is connected and
\[
\rho_G(A\cup C)=\rho_G(A)+\rho_H(C).
\]
Suppose that some component $C$ satisfies $\rho_H(C)\le 2-\eta$. Then $\rho_G(A\cup C)\le\eps+2$. Since $H-C=G-(A\cup C)$, the maximality of $A$ gives $|V(H-C)|\le6$. Moreover,
\[
\begin{aligned}
e(H-C)&=4|V(H-C)|-8+\eps-\rho_G(A\cup C)\\
&\ge4|V(H-C)|-10.
\end{aligned}
\]
If $H-C$ had five or six vertices, the edge bound would allow at most zero or one missing edge, respectively, so $H-C$ would contain a $K_5$, contrary to Lemma~\ref{lem:noK5}. Hence $|V(H-C)|\le4$. Every other component $D$ of $H-X$ has at most $4-k$ vertices, so each vertex of $D$ has degree at most three in $H$. Consequently $\rho_H(D)\le-|D|\le2-\eta$. Applying the same argument to $D$ gives $|V(H-D)|\le4$, so $|C|\le4-k$ as well.

Thus $|V(H)|=|V(H-C)|+|C|\le8-k$, which forces $k\le1$. All vertices outside $X$ have degree at most three. Since $|X|\le1$, the degree sum gives $e(H)\le2(|V(H)|-1)$, contrary to $e(H)\ge4|V(H)|-10$ and $|V(H)|\ge7$.

Consequently every component $C$ of $H-X$ satisfies $\rho_H(C)\ge 3-\eta$. There are at least two components. Their weights count every edge of $H$ outside $H[X]$ once and subtract $4(|V(H)|-k)$. Hence by~\eqref{eq:eH},
\[
2(3-\eta)\le \sum_C \rho_H(C)=4k-8-\eta-e(H[X]).
\]
Thus
\[
14-\eta+e(H[X])\le 4k.
\]
As $\eta\le 2$ and $k\le 3$, equality must hold throughout. Hence $k=3$, $\eta=2$, and $e(H[X])=0$, with exactly two components, each of weight one.
\end{proof}

Let $M=G/A$, and let $a_0$ be the vertex obtained by contracting $A$. Suppose first that $H$ is $4$-connected. Then $M$ is $5$-connected: a separating set of at most four vertices avoiding $a_0$ would separate $G$, while one containing $a_0$ would give a separating set of $H$ of size at most three. Its surplus is
\[
\eps(M)=|T|-4-\eta .
\]
By $5$-connectivity $|T|\ge 5$, so $\eps(M)\ge 0$ when $|T|\ge 6$. If $|T|=5$, then by~\eqref{eq:sepweight} and Lemma~\ref{lem:moving}(b) the other strict side has weight $\rho_G(V(H)\setminus T)=12-e(G[T])-\eta\ge 4$. By Lemma~\ref{lem:twocomp}, $A$ is therefore the light side, so $\rho_G(A)\le1$. Since $\eps\ge0$, we have $\eta=\rho_G(A)-\eps\le1$, and again $\eps(M)\ge0$. This contradicts Corollary~\ref{cor:contraction}.

We may therefore assume that $H$ has a separating set of size three. By Claim~\ref{cl:H3conn}, $\eta=2$, so $\rho_G(A)=\eps+2$. We next show that every nonempty set $F\subseteq V(H)\setminus T$ with $|\bd_G F|=5$ is light.

Suppose otherwise, and put $S=\bd_G F$. By Lemma~\ref{lem:twocomp}, $G-S$ has exactly two components. Since $F$ is a union of components of $G-S$ and $A$ is disjoint from $F\cup S$, these components are $F$ and a light component $A'$ containing $A$. The containment is strict, since $\rho_G(A)=\eps+2>1\ge\rho_G(A')$. Moreover, $|F|\ge2$, since a singleton with a five-vertex boundary has weight one, whereas $F$ is heavy. Hence $|V(G)\setminus A'|=5+|F|\ge7$, so $A'$ contradicts the maximality of $A$. Every such $F$ is therefore light.

Let $X$ be a separating set of $H$ of size three, and let $C,D$ be the two components of $H-X$. We claim that $|C\cap T|,|D\cap T|\ge3$. By symmetry, suppose that $1\le|C\cap T|\le2$, and put $h=|C\cap T|$ and $F=C\setminus T$.

If $F\ne\varnothing$, then $\bd_G F\subseteq X\cup(C\cap T)$. By $5$-connectivity, this forces $h=2$ and $|\bd_G F|=5$, so $F$ is light by the preceding argument. If $h=1$, then $F=\varnothing$. Since $F$ is disjoint from $T$, it has no neighbor in $A$, so $\rho_H(F)=\rho_G(F)$. Using $e(H[C\cap T])\le\binom{h}{2}$ and $e_H(C\cap T,X)\le3h$, we obtain
\[
1=\rho_H(C)=\rho_G(F)+e(H[C\cap T])+e_H(C\cap T,X)-4h\le
\begin{cases}
-1 & \text{if } h=1,\\
0 & \text{if } h=2,
\end{cases}
\]
a contradiction.

Choose a separating set $X$ of $H$ of size three and a component $D$ of $H-X$ with $|D|$ minimum among all such choices; let $C$ be the other component. Let $H_D$ be obtained from $H[D\cup X]$ by adding all edges on $X$. We claim that $H_D$ is $4$-connected.

Indeed, $H_D-X=H[D]$ is connected. Suppose that $H_D-W$ is disconnected for some $W\subseteq V(H_D)$ with $|W|\le3$ and $W\ne X$. Since $X\setminus W$ is a nonempty clique, some component $D'$ of $H_D-W$ is disjoint from $X$. Its boundary in $H$ is contained in $W$ and separates $D'$ from $C$. Since $H$ is $3$-connected and $|W|\le3$, we have $\bd_H D'=W$ and $|W|=3$. As $W\ne X$, it meets $D$. Hence $D'$ is a component of $H-W$ properly contained in $D$, contrary to the choice of $D$. Since $|D\cap T|\ge3$, the graph $H_D$ has at least six vertices and is therefore $4$-connected.

The graph $M$ is $4$-connected: a separating set of at most three vertices avoiding $a_0$ would separate $G$, while one containing $a_0$ would separate $H$ with at most two vertices, contrary to Claim~\ref{cl:H3conn}. Put $S=X\cup\{a_0\}$. Since every vertex of $X$ has a neighbor in $C$ and $C\cap T\ne\varnothing$, we have $\bd_M C=S$. Moreover,
\[
\rho_M(C)=\rho_H(C)+|C\cap T|=1+|C\cap T|\ge4.
\]
\Needspace{4\baselineskip}
The graph $M[C\cup S]$, rooted at $S$, is internally $4$-connected. Indeed, for every nonempty $U\subseteq C$, its boundary in $M[C\cup S]$ equals $\bd_M U$, which separates $U$ from the nonempty set $D$. Hence $|\bd_M U|\ge4$, since $M$ is $4$-connected. Thus the rooted graph is $4$-light, with rooted weight $\rho_M(C)\ge4$, and Theorem~\ref{thm:rootedK4} yields a $K_4$ minor rooted at $S$.

Let $(B_s:s\in S)$ be a model of $K_4$ in $M[C\cup S]$ rooted at $S$. Form $M'$ from the induced subgraph $M[D\cup\bigcup_{s\in S}B_s]$ by contracting each $B_s$. Label the image of $B_x$ by $x$ for each $x\in X$, and the image of $B_{a_0}$ by $a_1$. Then $V(M')=D\cup X\cup\{a_1\}$ and $|V(M')|=|D|+4$. The graph $M'$ contains every edge of $H[D\cup X]$, all edges on $X\cup\{a_1\}$ from the rooted $K_4$, and the edge $a_1d$ for every $d\in D\cap T$ since $da_0\in E(M)$. In particular, $H_D$ is a spanning subgraph of $M'-a_1$.

We verify that $M'$ is $5$-connected. It has at least seven vertices because $|D\cap T|\geq3$. Let $Z\subseteq V(M')$ have size at most four. If $a_1\in Z$, then $M'-Z$ contains as a spanning subgraph the graph obtained from $H_D$ by deleting at most three vertices. This graph is connected because $H_D$ is $4$-connected.

Suppose instead that $a_1\notin Z$. The set $A\cup C$ is connected because $C\cap T\ne\varnothing$. Let $N=G/(A\cup C)$, with $a_1$ the contracted vertex. Then $V(N)=V(M')$ and $E(N)\subseteq E(M')$. Indeed, the edges of $N$ within $D\cup X$ are in $H[D\cup X]$. If $a_1d\in E(N)$ with $d\in D$, then $d\in T$ because $C$ is anticomplete to $D$. Finally, $a_1$ is adjacent to all of $X$ in $M'$. Since $a_1\notin Z$, the graph $N-Z=(G-Z)/(A\cup C)$ is connected. Its spanning supergraph $M'-Z$ is therefore connected. This proves that $M'$ is $5$-connected.

The edges of $H$ incident with $D$, the six edges of the clique on $X\cup\{a_1\}$, and the edges from $a_1$ to $D\cap T$ are three disjoint families of edges in $M'$. Therefore
\begin{align*}
 e(M')
 &\geq e(H[D])+e_H(D,X)+6+|D\cap T|\\
 &=4|D|+\rho_H(D)+6+|D\cap T|\\
 &\geq4|D|+10
  =4|V(M')|-8+2.
\end{align*}
Thus $\eps(M')\geq2$. Since $|A|\geq2$ and $C$ is nonempty, $M'$ has fewer vertices than $G$. By Lemma~\ref{lem:small}, a smaller $5$-connected minor of nonnegative surplus has surplus zero, contrary to $\eps(M')\ge2$.
\end{proof}

\Needspace{9\baselineskip}
\section{Completion of the proof of Theorem~\ref{thm:main}}\label{sec:completion}

\begin{lemma}\label{lem:6conn}
The graph $G$ is $6$-connected.
\end{lemma}

\begin{proof}
If $S$ is a $5$-separator, then by Lemma~\ref{lem:twocomp}, $G-S$ has exactly two components, one light and one heavy. The heavy component has at least two vertices, since a singleton component has weight one. If the light component $F$ also had at least two vertices, then $|V(G)\setminus F|\ge 7$, and Lemma~\ref{lem:connected-set-bound} would give $\rho(F)\ge\eps+3\ge3$, contrary to $F$ being light. Thus $F=\{v\}$, where $d_G(v)=5$ and $N_G(v)=S$.

If two vertices $u,v$ of degree five were adjacent, then $\rho_G(\{u,v\})=5+5-1-8=1$. Since $n-2\ge7$, this again contradicts Lemma~\ref{lem:connected-set-bound}. Hence the vertices of degree five form an independent set.

Let $v$ be a vertex of degree five. Every edge incident with $v$ is $5$-contractible. Indeed, by Observation~\ref{obs:contractible}, an edge $uv$ that is not $5$-contractible would give a $5$-separator $S$ containing $u$ and $v$. By the first paragraph, some vertex $z\notin S$ has degree five and satisfies $N_G(z)=S$. Thus $v$ and $z$ are adjacent degree-five vertices, a contradiction. Since $N_G(v)$ is not a clique by Lemma~\ref{lem:noK5}, choose distinct $u,w\in N_G(v)$ with $uw\notin E(G)$. Then $N_G(u)\cap N_G(v)\subseteq N_G(v)\setminus\{u,w\}$, which has three vertices. Therefore
\[
\eps(G/uv)=\eps+3-|N_G(u)\cap N_G(v)|\ge0,
\]
contrary to Corollary~\ref{cor:contraction}. Hence $G$ has no vertex of degree five, and therefore no $5$-separator.
\end{proof}

We also use the following lemma, whose proof is given in Appendix~\ref{app:deg7}.

\begin{lemma}\label{lem:deg7}
Let $J$ be a graph on seven vertices with $\delta(J)\ge 4$ and no $K_4$ subgraph. Let $J^{+}$ be obtained from $J$ by adding two vertices $v$ and $z$, where $v$ is adjacent to every vertex of $J$ and $z$ is adjacent to at least six vertices of $J$. Then $J^{+}$ contains a $\Km$ minor.
\end{lemma}

\begin{proof}[Proof of Theorem~\ref{thm:main}]
By Lemma~\ref{lem:6conn}, $G$ is $6$-connected, so $G/uv$ is $5$-connected for every edge $uv$. Since
\[
\eps(G/uv)=\eps+3-|N_G(u)\cap N_G(v)|,
\]
Corollary~\ref{cor:contraction} gives
\begin{equation}\label{eq:triangles}
|N_G(u)\cap N_G(v)|\ge 4+\eps\qquad\text{for every edge } uv\in E(G).
\end{equation}
Let $d=\delta(G)$, and choose a vertex $v$ of degree $d$. For each $u\in N_G(v)$, the vertices $u$ and $v$ have at most $d-1$ common neighbors, so~\eqref{eq:triangles} gives $\eps\le d-5$. Therefore
\[
nd\le 2e(G)=8n-16+2\eps\le8n+2d-26.
\]
Thus $(n-2)(d-8)\le-10$, so $d\le7$. Since $G$ is $6$-connected, $d\in\{6,7\}$. Put $J=G[N_G(v)]$. By~\eqref{eq:triangles} and $\eps\ge0$, we have $\delta(J)\ge4$, and by Lemma~\ref{lem:noK5}, $J$ contains no $K_4$.

If $d=6$, the complement of $J$ has maximum degree at most one, and its independence number is at most three since $J$ has no $K_4$. A graph on six vertices with maximum degree at most one and independence number at most three is a perfect matching, so $J\cong K_{2,2,2}$, contrary to Lemma~\ref{lem:octa}.

If $d=7$, then $n\ge9$ ensures that $G-N_G[v]$ has a component. Let $Z$ be its vertex set. By Lemma~\ref{lem:6conn}, it has at least six neighbors in $N_G(v)$. Let $z$ be the vertex obtained by contracting $Z$ and let $Q=(G/Z)[N_G(v)\cup\{v,z\}]$. Then $Q[N_G(v)]=J$, the vertex $v$ is adjacent to every vertex of $J$, and $z$ has at least six neighbors in $J$. Lemma~\ref{lem:deg7} gives a $\Km$ minor in $Q$ and hence in $G$, the final contradiction.
\end{proof}

\Needspace{10\baselineskip}
\section{An extension to \texorpdfstring{$4$}{4}-bilight graphs}\label{sec:bilight}

\begin{proof}[Proof of Theorem~\ref{thm:bilight}]
Let $G$ be a $4$-bilight graph on $n\ge3$ vertices with $\eps(G)\ge0$ and no $\Km$ minor. We proceed by induction on $n$. The edge bound is impossible for $3\le n\le6$ and forces a $\Km$ subgraph when $n=7$, so $n\ge8$.

Suppose first that $G$ has a reducible set, and choose an inclusion-maximal such set $U$. Its reduction $G'$ is a smaller $4$-bilight minor of $G$ by~\cite[Lemma~3.3]{DNR} (see also~\cite[Lemma~2.2(2)]{CDTY}). Let $a$ be the number of new edges with both ends in $V(G)\setminus U$. Since the new vertex in a dart reduction has degree four,
\[
\eps(G')-\eps(G)=a-\rho_G(U)\ge0.
\]
Since $|V(G')|\ge3$, induction gives $\eps(G')=0$ and an induced copy of $\Koct$ in $G'$. Hence $\eps(G)=0$ and $a=0$. Thus $G'$ and $G$ induce the same graph on $V(G)\setminus U$. The new vertex in a dart reduction has degree four and cannot belong to the copy of $\Koct$. Hence this copy is also induced in $G$, proving the theorem in this case. We may therefore assume that $G$ has no reducible set.

To show that deleting a vertex preserves $4$-bilightness, we first rule out certain pairs of anticomplete sets of positive weight whose boundaries have size at most five.

For a nonempty set $X\subseteq V(G)$, let $R_X=G[N_G[X]]$ and $H_X=G-X$, both rooted at $\bd X$. If $|N_G[X]|\ge3$, then $H_X$ has no reducible set of nonroots: such a set is anticomplete to $X$, so its boundary and weight are unchanged in $G$, and its complement in $G$ contains $N_G[X]$.

\begin{claim}\label{cl:bilight-one}
If $|\bd X|=5$ and $\rho(X)\ge2$, then $H_X$ is $4$-light.
\end{claim}

\begin{proof}

Otherwise, choose a nonempty set $L$ disjoint from and anticomplete to $X$ with $|\bd L|\le4$ and $\rho(L)>0$. In each of $R_X$ and $H_L$, every set of nonroots is anticomplete to $L$ and has the same boundary and weight as in $G$. By $4$-bilightness, each such set with boundary of size at most four has nonpositive weight, so both graphs are $4$-light. The rooted weight of $R_X$ is $\rho(X)\ge2$. The rooted weight of $H_L$ is nonpositive because its set of all nonroots has boundary contained in $\bd_G L$.

By Theorem~\ref{thm:cdty}, $R_X$ contains a $W^+$-model. Since $X$ is anticomplete to $L$, its closed neighborhood lies in $H_L$ and $X$ contains no root of $H_L$. Thus $R_X$ is a closed side of a separation of $H_L$ of order five with separator $\bd X$ and with all the roots of $H_L$ on the opposite closed side. Since $|\bd L|\le4$, there are no five vertex-disjoint paths from $\bd L$ to $N_G[X]$. Hence~\cite[Lemma~2.3]{CDTY} gives a reducible set of nonroots in $H_L$. But $|N_G[L]|\ge6$, since otherwise each vertex of $L$ would have degree at most four and $\rho(L)\le0$. The preceding observation then rules out this reducible set.
\end{proof}

\begin{claim}\label{cl:bilight-two}
There are no disjoint, anticomplete nonempty sets $X,Y$ such that each $Z\in\{X,Y\}$ satisfies either $|\bd Z|\le4$ and $\rho(Z)>0$, or $|\bd Z|=5$ and $\rho(Z)\ge2$.
\end{claim}

\begin{proof}

If both boundaries have size at most four, we contradict $4$-bilightness. If exactly one, say $\bd X$, has size five, then $\rho(X)\ge2$ and $Y$ contradicts the $4$-lightness of $H_X$ given by Claim~\ref{cl:bilight-one}. Thus both boundaries have size five. By Claim~\ref{cl:bilight-one}, both $H_X$ and $H_Y$ are $4$-light. Since $X$ is anticomplete to $Y$, every set of nonroots of $R_X$ is a set of nonroots of $H_Y$ with the same boundary and weight. Hence $R_X$ is also $4$-light. Thus both closed sides of the separation $(X,\bd X,V(G)\setminus N_G[X])$ are $4$-light. By Lemma~\ref{lem:orient-light}, one closed side contains a rooted $K_5$. It must be $R_X$, since Theorem~\ref{thm:cdty} gives a $W^+$-model in $R_X$, which would combine with a rooted $K_5$ in $H_X$ to give a $\Km$ minor by Observation~\ref{obs:glue}.

Similarly, $R_Y$ is $4$-light and contains a $W^+$-model. As $X$ and $Y$ are anticomplete, $R_Y$ is a closed side of a separation of $H_X$ of order five with separator $\bd Y$ and with all the roots of $H_X$ on the opposite closed side. Since $H_X$ is $4$-light and has no reducible set of nonroots, \cite[Lemma~2.3]{CDTY} gives five disjoint $\bd X$--$N_G[Y]$ paths. Truncate each path at its first vertex in $N_G[Y]$, taking a trivial path when its start already belongs to $N_G[Y]$. Since $X$ and $Y$ are anticomplete, no path starts in $Y$. The five resulting paths meet $N_G[Y]$ only at their ends, which are precisely the five vertices of $\bd Y$. Add the vertices of each path to the branch set of the $W^+$-model containing its end in $\bd Y$, and take the start of the path in $\bd X$ as the new root of that branch set. The paths are vertex-disjoint and each meets the original model only in its designated branch set. Thus the resulting seven branch sets form a $W^+$-model in $H_X$ rooted at $\bd X$. Together with the rooted $K_5$ in $R_X$, this gives a $\Km$ minor by Observation~\ref{obs:glue}, a contradiction.
\end{proof}

Suppose that $G-v$ is not $4$-bilight for some vertex $v$. Let $X,Y$ be disjoint, anticomplete nonempty sets of positive weight in $G-v$, each with boundary of size at most four in $G-v$. They remain disjoint and anticomplete in $G$, and for each $Z\in\{X,Y\}$ we have $\rho_G(Z)\ge\rho_{G-v}(Z)>0$ and $|\bd_G Z|\le5$. If $|\bd_G Z|=5$, then $v$ has a neighbor in $Z$, so $\rho_G(Z)\ge\rho_{G-v}(Z)+1\ge2$. This contradicts Claim~\ref{cl:bilight-two}.

If some vertex $v$ has degree at most four, then $\eps(G-v)\ge\eps(G)\ge0$. By induction, $G-v$ contains an induced copy of $\Koct$ and $\eps(G-v)=0$. The copy is also induced in $G$, and $\eps(G)=0$. We may therefore assume that $\delta(G)\ge5$.

Suppose that $G$ is not $5$-connected, and choose a minimum separating set $S$ of size $k\le4$, allowing $k=0$ if $G$ is disconnected. By $4$-bilightness, some component $B$ of $G-S$ has weight at most zero. By the choice of $S$, we have $\bd B=S$, and $G[B\cup S]$, rooted at $S$, is internally $k$-connected. Every nonroot has degree at least five, and $|V(G)\setminus B|\ge6$, since the complement contains a vertex of another component and all its neighbors.

By Lemma~\ref{lem:dart}, the graph $G[B\cup S]$ contains a clique on $S$ as a rooted minor if $k\le3$, and a dart as a rooted minor if $k=4$. In the latter case, the degree condition gives $|B|\ge2$. Thus $B$ is reducible, a contradiction.

Hence $G$ is $5$-connected. By Theorem~\ref{thm:main}, $G\cong\Koct$ and $\eps(G)=0$. This completes the induction.
\end{proof}

\appendix

\section{Proof of the local rooted-minor lemma}\label{app:local}

\begin{proof}[Proof of Lemma~\ref{lem:local}]
Recall that $L$ has $d\in\{6,7,8\}$ vertices and minimum degree at least four. In $L^+$ the added vertex $h$ is adjacent to every vertex of $L$. Fix a set $R$ of five roots in $L$, and put $W=V(L)\setminus R$ and $s=|W|=d-5\in\{1,2,3\}$. Let $F$ be the complement of $L[R]$, so that the edges of $F$ are exactly the missing edges between roots, and let $m=e(F)$. Our task is to make the five rooted branch sets pairwise adjacent.

If $F$ has an independent set $I$ of size four and $R\setminus I=\{x\}$, set $B_x=\{x,h\}$ and $B_y=\{y\}$ for $y\in I$. These sets form a $K_5$ model rooted at $R$. We may therefore assume that $\alpha(F)\le3$. For each root $x$, let $A_x=N_L(x)\cap W$. Since $d_L(x)\ge 4$ and $x$ has exactly $4-d_F(x)$ neighbors in $R$,
\begin{equation}\label{eq:lists}
|A_x|\ge d_F(x),\qquad \Delta(F)\le s\le 3,\qquad \alpha(F)\le 3 .
\end{equation}

We first treat the case $m\ge 6$, without determining $F$. We claim that $L^+$, rooted at $R$, is then internally $5$-connected. A nonempty set of nonroots containing $h$ is adjacent to all five roots, and a single vertex of $W$ has degree at least five in $L^+$. Suppose that $U\subseteq W$ has at least two vertices and a boundary of size at most four. The boundary contains $h$, so at most three roots, say $b$ of them, are adjacent to $U$. For every other root $x$ we have $A_x\subseteq W\setminus U$, so~\eqref{eq:lists} gives $d_F(x)\le |W\setminus U|\le1$. Counting the edges of $F$ inside these $b$ roots and those at the other roots gives
\[
m\le\binom b2+(5-b)\,|W\setminus U|\le\binom b2+5-b\le 5\qquad(0\le b\le 3),
\]
a contradiction. Hence $L^+$ is internally $5$-connected, and in particular $4$-light. Since $e(L)\ge 2d$, its rooted weight is
\[
r(L^+,R)=e(L)+d-e(L[R])-4(d-4)\ge m+6-d\ge m-2 .
\]
Since $\Delta(F)\le3$ and $F$ has five vertices, $m\le7$. Thus $m\in\{6,7\}$, and the bound $r(L^+,R)\ge m-2$ gives $t(r(L^+,R))\ge m$, since $t(4)=6$ and $t(5)=8$. By Theorem~\ref{thm:dvorak}, choose a model $(B_x:x\in R)$ of $F$ in $L^+$ rooted at $R$. For each pair $xy$ of distinct roots not in $E(F)$, the edge $xy$ of $L[R]$ joins $B_x$ and $B_y$. Hence these branch sets form a $K_5$ model rooted at $R$.

Assume now that $m\le5$. In each case below, one branch set consists of a root and $h$, making it adjacent to every other rooted branch set. Every branch set not explicitly specified is the singleton consisting of its root. The constructions below use vertices of $W$ to make $B_x$ and $B_y$ adjacent for the specified edges $xy\in E(F)$.
\begin{enumerate}[label=(\roman*)]
\item For an edge $ab\in E(F)$, both $A_a$ and $A_b$ are nonempty by~\eqref{eq:lists}. Given a path $P$ in $L[W]$ from $A_a$ to $A_b$, take $B_a=\{a\}\cup V(P)$ and $B_b=\{b\}$. Such a path exists if $L[W]$ is connected. If $L[W]$ is disconnected, it has an isolated vertex $w$ since $|W|\le3$. This vertex is adjacent to at least four roots since $\delta(L)\ge4$. If $A_a\cap A_b\neq\emptyset$, we may take $P$ to be a one-vertex path at any vertex of the intersection.
\item Suppose that $ab,bc\in E(F)$ and that both $A_a\cap A_b$ and $A_b\cap A_c$ are nonempty. If possible, choose distinct $w_1\in A_a\cap A_b$ and $w_2\in A_b\cap A_c$, and take $B_a=\{a,w_1\}$, $B_b=\{b\}$ and $B_c=\{c,w_2\}$. Otherwise both intersections equal $\{w\}$ for some $w$, and we take $B_a=\{a\}$, $B_b=\{b,w\}$ and $B_c=\{c\}$.
\item For a triangle $abc$ in $F$, assume that $|A_a|,|A_b|,|A_c|\ge2$. If $w\in A_a\cap A_b\cap A_c$, we may choose the labels so that there is a vertex $w'\in(A_a\cap A_b)\setminus\{w\}$, since there are at most two vertices of $W$ other than $w$. Take $B_a=\{a,w'\}$, $B_b=\{b\}$ and $B_c=\{c,w\}$. If the triple intersection is empty, then $|W|=3$ and the three sets are distinct two-element subsets of $W$. Let $w_{ab},w_{bc},w_{ca}$ be the three distinct vertices in the pairwise intersections. Take $B_a=\{a,w_{ab}\}$, $B_b=\{b,w_{bc}\}$ and $B_c=\{c,w_{ca}\}$.
\end{enumerate}

Suppose first that $\Delta(F)\le 2$. Then $F$ is a disjoint union of paths and cycles on five vertices with $\alpha(F)\le 3$. Since a path on $p$ vertices has independence number $\lceil p/2\rceil$, if $F$ has no cycle then exactly one of its components has odd order; if $F$ has a cycle, it has length three, four or five. This leaves the following eight possibilities, which we treat in turn:
\[
2P_2+P_1,\quad P_4+P_1,\quad P_3+P_2,\quad C_3+2P_1,\quad C_3+P_2,\quad C_4+P_1,\quad P_5,\quad C_5 .
\]

Suppose that $F\cong 2P_2+P_1$ or $F\cong P_4+P_1$. In the first case label the two disjoint edges $ab,cd$. In the second case label the path $abcd$. In either case, choose the labels so that there is a path $P$ in $L[W]$ from $A_a$ to $A_b$. Such a labeling exists by~(i): when $L[W]$ is disconnected, an isolated vertex is adjacent to both ends of at least one of the disjoint edges $ab,cd$. Take $B_a=\{a\}\cup V(P)$ and $B_c=\{c,h\}$. These sets, together with the singleton branch sets at the remaining roots, give all the required adjacencies.

Suppose that $F\cong P_3+P_2$, with edges $ab,bc,de$. If there is a path $P$ in $L[W]$ from $A_d$ to $A_e$, set $B_d=\{d\}\cup V(P)$ and $B_b=\{b,h\}$. Otherwise $L[W]$ is disconnected by (i), and an isolated vertex $w$ is adjacent to all of $a,b,c$ since it is adjacent to at least four roots and cannot be adjacent to both $d$ and $e$. Set $B_b=\{b,w\}$ and $B_d=\{d,h\}$.

Suppose that $F\cong C_3+2P_1$, with edges $ab,bc,ca$. The sets $A_b,A_c$ each have at least two elements by~\eqref{eq:lists} and are contained in a set of at most three vertices. Choose $w\in A_b\cap A_c$. Set $B_a=\{a,h\}$ and $B_b=\{b,w\}$.

Suppose that $F\cong C_3+P_2$, with edges $ab,bc,ca,de$. Set $B_d=\{d,h\}$ and use (iii) for the branch sets at $a,b,c$.

Suppose that $F\cong C_4+P_1$, with edges $ab,bc,cd,da$. Set $B_a=\{a,h\}$. The sets $A_b,A_c,A_d$ each have at least two elements by~\eqref{eq:lists}, so the intersections $A_b\cap A_c$ and $A_c\cap A_d$ are nonempty. Use (ii) to define the branch sets at $b,c,d$.

Suppose that $F\cong P_5$, with vertices $r_1,\ldots,r_5$ in path order. If the ends of either end edge have a common neighbor in $W$, reverse the ordering if necessary so that $A_{r_4}\cap A_{r_5}\ne\varnothing$. In this case, set $B_{r_2}=\{r_2,h\}$. Since $A_{r_3}\cap A_{r_4}\ne\varnothing$ by~\eqref{eq:lists}, construction (ii) gives the branch sets at $r_3,r_4,r_5$.

Otherwise, $A_{r_4}\cap A_{r_5}=\varnothing$ and $A_{r_1}\cap A_{r_2}=\varnothing$. Set $B_{r_2}=\{r_2,h\}$. Since $|A_{r_4}|\ge2$ and $|A_{r_5}|\ge1$, we have $W=A_{r_4}\cup\{q\}$ with $A_{r_5}=\{q\}$. The vertex $q$ has at most three neighbors in $R$, since it misses $r_4$ and at least one of $r_1,r_2$. Thus $q$ has a neighbor $t\in W\setminus\{q\}$ by $\delta(L)\ge4$. Set $B_{r_4}=\{r_4,t,q\}$. The edges $r_4t,tq$ make this set connected, the edge $qr_5$ joins it to $B_{r_5}$, and $\{t,q\}\cap A_{r_3}\ne\varnothing$ gives an edge to $B_{r_3}$.

Suppose that $F\cong C_5$, with vertices $r_0,\ldots,r_4$ in cyclic order. All indices are read modulo five. Choose the cyclic labeling so that there are vertices $w\in A_{r_0}\cap A_{r_1}\cap A_{r_2}$ and $t\in(A_{r_2}\cap A_{r_3})\setminus\{w\}$, as we show below. We then put $h$ in $B_{r_4}$ and use $w$ and $t$ to make $B_{r_i}$ and $B_{r_{i+1}}$ adjacent for $i=0,1,2$. Each $A_{r_i}$ has at least two elements. Some three consecutive sets have a common element $w\in W$. Otherwise every consecutive triple would consist of the three distinct two-element subsets of $W$, so $A_{r_i}=A_{r_{i+3}}$ for every $i$, which would make all five sets equal.

If some set omits $w$, choose $j$ with $w\in A_{r_{j-2}}\cap A_{r_{j-1}}\cap A_{r_j}$ and $w\notin A_{r_{j+1}}$. Then $A_{r_j}\cap A_{r_{j+1}}$ contains a vertex $t\ne w$, since both sets have at least two elements. If all sets contain $w$, choose $w_i\in A_{r_i}\setminus\{w\}$ for each $i$. Since there are at most two possible values and the cycle has odd length, two consecutive choices agree, say $w_j=w_{j+1}=t$. In both cases we may rotate the labels to have $w\in A_{r_0}\cap A_{r_1}\cap A_{r_2}$ and $t\in(A_{r_2}\cap A_{r_3})\setminus\{w\}$. Take the branch sets
\[
\{r_0\},\quad\{r_1,w\},\quad\{r_2,t\},\quad\{r_3\},\quad\{r_4,h\}.
\]
The edges $r_0w$, $wr_2$, $tr_3$, $r_3h$ and $hr_0$ give the adjacencies between branch sets corresponding to the edges $r_0r_1$, $r_1r_2$, $r_2r_3$, $r_3r_4$ and $r_4r_0$ of $F$, respectively.

Suppose finally that $\Delta(F)=3$, and let $x$ be a vertex of degree three in $F$, with $N_F(x)=\{a,b,c\}$; let $y$ be the fifth root. By~\eqref{eq:lists}, $s=3$, and $F-x$ has at most two edges since $m\le5$. If $F-x$ has no edge, set $B_x=\{x,h\}$. If its only edge is $pq$ with $p,q\in\{a,b,c\}$, choose $w\in A_p\cap A_q$, which exists since both sets have at least two elements. Set $B_x=\{x,h\}$ and $B_p=\{p,w\}$. If the only edge of $F-x$ is $ay$, and there is a path $P$ in $L[W]$ from $A_a$ to $A_y$, set $B_x=\{x,h\}$ and $B_a=\{a\}\cup V(P)$. If no such path exists, an isolated vertex $w$ is adjacent to $x,b,c$, since it has at least four neighbors in $R$ and is not adjacent to both $a$ and $y$. Set $B_a=\{a,h\}$ and $B_x=\{x,w\}$.

If the edges of $F-x$ are $pq,qr$, both intersections $A_p\cap A_q$ and $A_q\cap A_r$ are nonempty. Indeed, when $q\in\{a,b,c\}$, it has degree three in $F$ and $A_q=W$. When $q=y$, all three sets have at least two elements. Set $B_x=\{x,h\}$ and use (ii) for $p,q,r$. If the edges of $F-x$ are disjoint, label them $ay,bc$. Set $B_a=\{a,h\}$ and use (iii) for the triangle $xbc$.

In every case we have obtained a $K_5$ minor rooted at $R$.
\end{proof}

\section{Proof of the degree-seven neighborhood lemma}\label{app:deg7}

\begin{proof}[Proof of Lemma~\ref{lem:deg7}]
Deleting the edge $vz$ if present, and if necessary one edge between $z$ and $J$, we may assume that $v$ and $z$ are not adjacent and that $z$ is adjacent to all vertices of $J$ except one vertex $u$. Let $F$ be the complement of $J$. Then $F$ has maximum degree at most two, and its independence number is at most three because $J$ has no $K_4$. Let $p_{\mathrm{odd}}$ and $c_{\mathrm{odd}}$ be the numbers of odd-order path and cycle components of $F$, respectively, counting an isolated vertex as a path. Summing the independence numbers of the components gives
\[
2\alpha(F)=7+p_{\mathrm{odd}}-c_{\mathrm{odd}}.
\]
Since $\alpha(F)\le3$, we have $c_{\mathrm{odd}}\ge p_{\mathrm{odd}}+1$. Thus, if there is one odd cycle, all other components have even order. If there are two, they must be two triangles, leaving one isolated vertex. Three odd cycles would require at least nine vertices. Hence $F$ is isomorphic to one of
\[
C_7,\qquad C_5+P_2,\qquad C_3+C_4,\qquad C_3+P_4,\qquad C_3+2P_2,\qquad 2C_3+P_1 .
\]

In several cases, it suffices to find a $K_5$ model in $J$ in which no branch set is the singleton $\{u\}$. Then both $v$ and $z$ are adjacent to every branch set. The five branch sets of this model, together with the singleton branch sets $\{v\}$ and $\{z\}$, form a $\Km$ model in $J^+$.

Suppose that $F\cong C_7$, and label the cycle $0,1,\dots,6$ with $u=0$. The branch sets
\[
\{0,3\},\quad\{1,5\},\quad\{2\},\quad\{4\},\quad\{6\}
\]
form a $K_5$ model in $J$. In each of $\{0,3\}$ and $\{1,5\}$ the two vertices are nonadjacent and have no common neighbor in $F$. Thus each set is connected in $J$, and every other vertex of $J$ is adjacent to at least one vertex of each set. The vertices $2,4,6$ are pairwise nonadjacent in $F$, so the singleton sets are pairwise adjacent in $J$.

Suppose that $F$ is isomorphic to $C_3+C_4$, $C_3+P_4$ or $C_3+2P_2$. Let $A=\{a_1,a_2,a_3\}$ be the vertex set of the triangle of $F$ and $B=\{b_1,b_2,b_3,b_4\}$ the remaining vertices. In $J$, $A$ is complete to $B$, and $J[B]$ is a matching with two edges, a path on four vertices, or a $4$-cycle, respectively. In all three cases $J[B]$ has an edge avoiding any prescribed vertex. Choose the labels so that $b_3b_4\in E(J[B])$, with $u\notin\{b_3,b_4\}$ if $u\in B$ and $u=a_1$ if $u\in A$. Take
\[
\{a_1,b_1\},\quad\{a_2,b_2\},\quad\{a_3\},\quad\{b_3\},\quad\{b_4\}.
\]
The sets $\{a_1,b_1\}$ and $\{a_2,b_2\}$ each induce an edge of $J$, and each is adjacent to all four other branch sets because $A$ is complete to $B$. The three singletons are pairwise adjacent since $b_3b_4\in E(J[B])$. Thus this is a $K_5$ model, and the set containing $u$ has two vertices.

Suppose that $F\cong 2C_3+P_1$. Then $J$ is the complete tripartite graph $K_{3,3,1}$; let $A=\{a_1,a_2,a_3\}$, $B=\{b_1,b_2,b_3\}$ and $\{c\}$ be its parts. If $u\ne c$, choose the labels so that $u\in\{a_1,b_1\}$. The sets $\{a_1,b_1\}$, $\{a_2,b_2\}$, $\{a_3\}$, $\{b_3\}$ and $\{c\}$ are connected and pairwise adjacent in $J$, giving the required $K_5$ model. If $u=c$, we use instead the seven branch sets
\[
\{a_1,b_1\},\quad\{a_2,z\},\quad\{a_3\},\quad\{b_2\},\quad\{b_3\},\quad\{c\},\quad\{v\}.
\]
The sets $\{a_1,b_1\}$ and $\{a_2,z\}$ are connected. The set $\{a_1,b_1\}$ is adjacent to every other branch set through the edges between $A$ and $B$ and the edges to $c$ and $v$. The set $\{a_2,z\}$ is adjacent to every other branch set through the edges from $z$ to $A\cup B$ and from $a_2$ to $c$ and $v$. Among the singleton sets, the only nonadjacent pair is $\{b_2\},\{b_3\}$. Thus the seven sets have twenty adjacencies.

Suppose finally that $F\cong C_5+P_2$. Label its vertices so that $E(F)=\{01,12,23,34,40,56\}$, with $u=0$ if $u$ lies on the cycle and $u=5$ otherwise. Consider the branch sets
\[
\{0,5\},\quad\{2,v\},\quad\{1\},\quad\{3\},\quad\{4\},\quad\{6\},\quad\{z\}.
\]
The sets $\{0,5\}$ and $\{2,v\}$ are connected. The set $\{0,5\}$ is adjacent to every other branch set since the vertices $0,\ldots,4$ are complete to $\{5,6\}$ in $J$, and $z$ is adjacent to at least one of $0,5$. In $\{2,v\}$, the vertex $v$ is adjacent to every singleton in $J$ and $2$ is adjacent to $z$. Among the singleton sets, $6$ and $z$ are adjacent to each other and to $1,3,4$. The edges $13$ and $14$ lie in $J$, so the only nonadjacent pair is $\{3\},\{4\}$. This gives a $\Km$ model.
\end{proof}

\section*{Use of generative AI}
ChatGPT and Claude were used to explore and check proof arguments and to edit the manuscript. The authors take full responsibility for its content.

\end{document}